\documentclass[11pt,a4paper]{article}

\usepackage{amssymb} 
\usepackage[intlimits]{amsmath}
\usepackage{amsfonts}
\usepackage{amsthm} 

\usepackage{color}
\usepackage[dvipsnames]{xcolor}

\usepackage{hyperref}
\hypersetup{colorlinks=true,linkcolor=RoyalPurple,citecolor=RoyalPurple}

\usepackage{cite}

\usepackage{graphicx}
\usepackage{geometry}

\let\oldsqrt\sqrt
\def\sqrt{\mathpalette\DHLhksqrt}
\def\DHLhksqrt#1#2{%
\setbox0=\hbox{$#1\oldsqrt{#2\,}$}\dimen0=\ht0
\advance\dimen0-0.2\ht0
\setbox2=\hbox{\vrule height\ht0 depth -\dimen0}%
{\box0\lower0.4pt\box2}}

\allowdisplaybreaks

\newcommand{\R}{\mathbb{R}} 
\newcommand{\N}{\mathbb{N}} 

\newcommand{\dist}{\textnormal{dist}} 

\newcommand{\eps}{\varepsilon}
\renewcommand{\phi}{\varphi}

\newcommand{\cE}{{\mathcal E}}

\newcommand{\cL}{{\mathcal L}}

\newcommand{\op}{\cL}

\newtheorem{thm}{Theorem}[section]
\newtheorem{cor}[thm]{Corollary}

\newtheorem{lem}[thm]{Lemma}
\newtheorem*{theorem*}{Theorem}

\theoremstyle{definition}
\newtheorem{definition}[thm]{Definition}
\newtheorem{remark}[thm]{Remark}
\newtheorem*{remark*}{Remark}
\newtheorem{example}[thm]{Example}

\title {Nonlocal Sobolev-Orlicz embeddings and boundedness of critical nonlocal equations}
\author{Rakesh Arora\footnote{
Department of Mathematical Sciences, Indian Institute of Technology (IIT-BHU), Varanasi 221005, India, rakesh.mat@iitbhu.ac.in
}
\
and
\
Sven Jarohs\footnote{Institut f\"ur Mathematik, Goethe-Universit\"at, Frankfurt, Robert-Mayer-Stra\ss e 10, D-60629 Frankfurt, jarohs@math.uni-frankfurt.de.}
}
\date{\today}

\begin{document}
\maketitle

\begin{abstract}
We study the energy space $D(\Omega)$ of nonlocal operators whose kernels are comparable to an even, non-integrable L\'evy kernel $j$. This class includes operators of arbitrarily small, in particular logarithmic, order. From the decreasing rearrangement of $j$ we construct an explicit Orlicz function $\Phi$ and prove the embedding $D(\Omega)\hookrightarrow L^\Phi(\Omega)$. Under a mild condition on $j$, this embedding is optimal: it is not compact, $D(\Omega)$ is not continuously embedded in any Orlicz space whose growth is strictly larger than $\Phi$, and it embeds compactly into every Orlicz space whose growth is strictly smaller than $\Phi$. We then prove, without De Giorgi or Moser iteration, that weak solutions of semilinear problems with possibly bounded exterior data are bounded when the nonlinearity grows at most like $\Phi(t)/t$. We complement our results with applications to the logarithmic Laplacian and fractional logarithmic Laplacian reaching in both cases the critical threshold.
\end{abstract}
 {\footnotesize
 \begin{center}

 \end{center}
}

\setcounter{section}{0}
\section{Introduction}

A standard first step in the regularity theory of semilinear elliptic equations is to show that weak solutions are bounded. For the fractional Dirichlet problem
\[
(-\Delta)^s u=f(x,u)\ \text{ in }\Omega,\qquad u=0\ \text{ in }\R^N\setminus\Omega,\qquad s\in(0,1],
\]
the classical argument combines the Sobolev embedding of the energy space into $L^{\frac{2N}{N-2s}}(\Omega)$ with a De Giorgi-Stampacchia or Moser iteration. It gives bounded solutions up to the critical growth $|f(x,t)|\le K(1+|t|^{\frac{N+2s}{N-2s}})$, see e.g.\, \cite{BL83} for $s=1$ and e.g.\ \cite{IMS15, ILPS16, SV14} for the case $s\in(0,1)$.

The classical De Giorgi–Stampacchia and Moser iteration schemes rely
on a Sobolev gain in the Lebesgue exponent, which vanishes as the
order of the operator approaches zero. The model case is the
logarithmic Laplacian $L_\Delta$, whose Fourier symbol is $2\ln|\xi|$
and which arises as the derivative of $(-\Delta)^s$ at $s=0$, see \cite{CW19}. Its energy space embeds into the Orlicz space generated by $t^2\ln(e+t)$, and the embedding into $L^p(\Omega)$ fails for every $p>2$, see \cite{AGV25}, due to short-range interaction and weakly singular kernel in $L_\Delta$. An iteration therefore has no gain of integrability to start from, and calls for a new way to show the boundedness of weak solution.

This example raises the following questions for nonlocal operators associated with general kernels:
\begin{itemize}
    \item \emph {How does the kernel determine the Orlicz embedding of the associated energy space?} 
\item \emph{Under what conditions are weak solutions bounded when the reaction has the critical growth dictated by that kernel?}
\end{itemize}

We answer both questions for operators whose kernel is comparable to an even, non-integrable L\'evy kernel $j$. This class contains the fractional, the logarithmic and the fractional logarithmic Laplacian \cite{CCH26}, as well as anisotropic and variable-coefficient versions of them. From the decreasing rearrangement of $j$ we construct an explicit Orlicz function $\Phi$ and prove three results:
\begin{enumerate}
    \item[(i)] $D(\Omega)\hookrightarrow L^\Phi(\Omega)$, and this target space is optimal;
    \item[(ii)] weak solutions whose nonlinearity grows at most like $\Phi(t)/t$ are bounded, and the proof uses no iteration;
    \item[(iii)] for $L_\Delta$ we have $\Phi(t)\sim\frac4N t^2\ln t$, and $\frac4N$ is a genuine threshold: solutions are bounded if $|f(x,t)|\le K+\mu|t||\ln|t||$ with $\mu<\frac4N$, while unbounded solutions exist for $\mu>\frac4N$.
\end{enumerate}

Throughout the manuscript, $k:\R^N\times \R^N\to[0,\infty]$ is a measurable \textit{symmetric} function and we assume that there is a measurable \textit{even} function $j:\R^N\to[0,\infty]$ such that the comparability
\begin{equation}\label{kernel compare}
\Lambda^{-1}j(x-y)\leq k(x,y)\leq \Lambda j(x-y) \quad\text{for all $x,y\in \R^N$} \tag{j1}
\end{equation}
and the L\'evy condition
\begin{equation}\label{kernel levy}
\int_{\R^N}\min\{1,|z|^2\}j(z)\, dz<\infty\quad\text{and}\quad \int_{\R^N}j(z)\, dz=\infty \tag{j2}
\end{equation}
are satisfied. Associated to $k$, we consider the operator
\begin{equation}\label{defi op}
\op u(x)=\lim_{\eps\to0^+}\int_{\R^N\setminus B_{\eps}(x)}(u(x)-u(y))k(x,y)\, dy\qquad \text{for $x\in \R^N$}
\end{equation}
and the associated bilinear form
\begin{equation}\label{defi bilinear}
\cE(u,v):=\frac12\iint_{\R^N\,\R^N}(u(x)-u(y))(v(x)-v(y))k(x,y)\, dxdy
\end{equation}
and study weak solutions to the problem
\begin{equation}\label{main prob}
\op u=f(x,u)\quad\text{in $\Omega$,}
\end{equation}
where $\Omega\subset \R^N$ is an open set, $B_\eps(x)$ is the ball centered at $x$ with radius $\eps>0$, and $f$ exhibits a certain critical growth with respect to kernel function $j$. For the details of these definitions and a collection of known properties, we refer to Section \ref{sec:prem}. For the purpose of this introduction, we recall that $\cE$ has a form domain on $L^2(\Omega)$ given by
\begin{equation}\label{defi space1}
D(\Omega):=\{u\in L^2(\Omega)\;:\; \cE(u,u)<\infty\}
\end{equation}
where $L^2(\Omega)$ is associated throughout with those $L^2$ functions on $\R^N$ which vanish in $\R^N\setminus \Omega$. We consider \textit{weak} solutions to \eqref{main prob}, which need not vanish in $\R^N\setminus \Omega$ and belong to the energy space
\begin{equation}\label{defi space2}
V(\Omega):=\left\{u\in L^2_{loc}(\R^N)\;:\; \int_{\Omega}\int_{\R^N}(u(x)-u(y))^2k(x,y)\, dxdy<\infty\right\}.
\end{equation}
It holds that $\cE$ is well-defined on $V(\Omega)\times D(\Omega)$ and $u$ is a solution to \eqref{main prob} if
\begin{equation}\label{defi weak sol}
\cE(u,v)=\int_{\Omega} f(x,u)v\, dx\quad\text{holds for all $v\in D(\Omega)$,}
\end{equation}
where $f$ needs to be such that the right-hand side is defined.

We emphasize that since $j$ does not belonging to $L^1(\R^N)$, \cite[Theorem 1.2]{JW20} yields that the embedding $D(\Omega)\hookrightarrow L^2(\Omega)$ is compact. Clearly, if $j$ would belong to $L^1(\R^N)$, then it holds $D(\Omega)=L^2(\Omega)$ and no regularity gain is to be expected in general from \eqref{main prob}.

\medskip\noindent\textbf{Concentration mass, concentrating energy scale and the function $\Phi$.}
All our results are expressed through the \emph{concentration mass}
\[
T_j(r)=\int_r^\infty j^\ast(\tau)\,d\tau,\qquad r>0,
\] and \emph{concentration energy scale}
\[
Q_j:(0,\infty)\to [0,\infty),\quad Q_j(r)=\int_{\R^N}\min\left\{1,\frac{|z|^2}{r^2}\right\} j(z)\, dz,
\]
where $j^\ast$ denotes the one dimensional decreasing rearrangement of $j$. Its meaning comes from a simple bound, see Lemma~\ref{tail} below: for every measurable $E\subset\R^N$,
\[
\cE(1_E,1_E)=\int_E\int_{\R^N\setminus E}k(x,y)\,dy\,dx\;\ge\;\Lambda^{-1}|E|\,T_j(|E|).
\]
Thus $T_j$ measures how much energy the kernel assigns to sets of small volume. We assume that $T_j$ grows at $0$ no faster than a power smaller than one:
\begin{equation}\label{T doubleing intro}\tag{$A_{T_j}$}
\begin{split}
&\text{There is $r_0\in(0,J)$, $C_T\geq1$, and $\gamma\in(0,1) $ such that}\\
&\qquad\qquad T_j(r)\le C_T\Big(\frac tr\Big)^{\gamma}T_j(t)\quad\text{for }0<r\le t\le r_0,
\end{split}
\end{equation}
where $J:=|\{j>0\}|$. Let $G(r):=\Lambda^{-1}\int_0^rT_j(\tau)\,d\tau$; under \eqref{T doubleing}, $G(r)$ is comparable to $\Lambda^{-1}rT_j(r)$ near $0$. With $t_0:=G(r_0)^{-1/2}$ we set
\[
\Phi(t):=\frac{1}{G^{-1}(t^{-2})}\ \ (t>t_0),\qquad \Phi(t):=\frac{t^2}{t_0^2\,r_0}\ \ (0\le t\le t_0),\qquad F_\ast(t):=\frac{\Phi(t)}{t^2}.
\]
This choice makes the bound above sharp for indicator functions: $\|1_E\|_{L^\Phi}^2=G(|E|)$, which is comparable to $|E|T_j(|E|)$, for $|E|\le r_0$. Moreover, $F_\ast$ is nondecreasing and $\Phi$ is doubling and equivalent to a Young function (Lemmas \ref{lem Phi} and \ref{phi is almost young} below). For $j(z)=|z|^{-N-2s}$ we get $\Phi(t)=c\,t^{2N/(N-2s)}$ for $t\ge t_0$. In contrast to \cite[Assumption~B]{F24}, which prescribes the Young function through $rT_j(r)$, the integrated scale $G$ is concave and strictly increasing. This removes any global invertibility requirement and covers finite-range kernels such as that of $L_\Delta$. 

Our first result shows that the indicator-function heuristic is exact and sharp on all of $D(\Omega)$.

\begin{thm}\label{thm intro}
Assume \eqref{kernel compare}, \eqref{kernel levy}, \eqref{T doubleing intro}, and let $\Omega\subset\R^N$ be open and bounded.
\begin{enumerate}
\item There is $C=C(\Omega)>0$ with $\cE(u,u)\ge C\|u\|_{L^\Phi(\Omega)}^2$ for all $u\in D(\Omega)$. If $|\Omega|\le r_0$, then $C$ depends only on $C_T$ and $\gamma$.
\item If $\Psi$ is a Young function with $\Psi(t)/\Phi(t)\to0$ as $t\to\infty$, then the embedding $D(\Omega)\hookrightarrow L^\Psi(\Omega)$ is compact.
\item If, in addition,
\begin{equation}\label{assump-embed}
    \liminf_{r\to0^+}\frac{T_j(r^N)}{Q_j(r)}>0,
\end{equation} 
then $D(\Omega)\hookrightarrow L^\Phi(\Omega)$ is not compact, and $D(\Omega)\not\hookrightarrow L^{\Psi}(\Omega)$ for every Young function $\Psi$ with $\Psi(t)/\Phi(t)\to\infty$ as $t\to\infty$.
\end{enumerate}
\end{thm}

To test the sharpness of $D(\Omega)\hookrightarrow L^\Phi(\Omega)$, we extend the concentration
argument of \cite{AGV25} to a general class of nonlocal operators. The concentration energy scale $Q_j$ determines the amplitude
$a_r=(r^NQ_j(r))^{-1/2}$, which keeps the energy of concentrating family uniformly bounded. The assumption \eqref{assump-embed} links the
energy normalization to the critical Orlicz scale and keeps
$L^\Phi$ norms of concentrating family  bounded away from zero as the supports shrink, which rules out compactness. Testing the same family in
$L^\Psi(\Omega)$ shows that continuity requires $\Psi(t) \lesssim \Phi(t)$ for $t \gg 1$.

Our second result uses the same level-set mechanism to prove boundedness.

\begin{thm}\label{thm intro bdd}
Assume \eqref{kernel compare}, \eqref{kernel levy}, \eqref{T doubleing intro}, let $\Omega\subset\R^N$ be open and bounded, and let $f$ be a Carath\'eodory function with $|f(x,t)|\le K+\mu|t|F_\ast(|t|)$ for some $K,\mu>0$. Suppose that one of the following holds:
\begin{enumerate}
\item[(1)] $\mu<1$ and $T_j$ satisfies \eqref{T doubleing intro} for all $\gamma\in(0,1)$ with $C_T=1$ and some $r_0(\gamma)\in(0,J)$;
\item[(2)] $\mu>0$ is arbitrary and there are $r_1\in(0,J)$, $\beta>0$, and $C_L>0$ with $T_j(r)\ge C_L(t/r)^{\beta}T_j(t)$ for $0<r\le t\le r_1$.
\item[(3)] $\mu>0$ is small enough.
\end{enumerate}
If $u\in V(\Omega)$ is a weak solution to \eqref{main prob} with $u1_{\R^N\setminus \Omega}\in L^{\infty}(\R^N\setminus \Omega)$, then $u\in L^\infty(\R^N)$.
\end{thm}

In contrast to De Giorgi-Stampacchia or Moser iteration schemes, here there is no iteration: the growth bound on $f$ is compared directly with the energy on every level. For an upper bound on a solution $u$, we test the weak formulation with $w=(u-t)^+$ and split the energy
into two terms: $\mathcal{E}(w,w)$ and interaction term $-\mathcal{E}((u-t)^-,w)$. The layer-cake formula expresses the first term level by level, with $T_j(|A_s|)$ bounding the kernel contribution at each level $s$, where $A_s=\{x\in\Omega:u(x)>s\}$. This yields a
lower bound for the levels above $t$ in terms of the shifted level density
integrals (see below \eqref{transition} and \eqref{shifted M}). The interaction term gives a second lower bound, by integrating the kernel contributions from a fixed lower cutoff up to $t$. The growth condition on $f$ governed by the kernel $j$, bounds the reaction term in terms of the same two quantities and for sufficiently large $t$, the energy bounds
absorb the reaction term bounds, leading to $w \equiv 0$ a.e. in $\mathbb{R}^N$.

We note that though in general the embedding cannot be true for $\Omega=\R^N$ depending on the reach of $j$. However, if $J=|\{j>0\}|=\infty$ and $r_0$ in Assumption \ref{T doubleing intro} can be chosen arbitrarily, then through a limiting argument we also have an embedding into an Orlicz space on $\R^N$:

\begin{thm}\label{orlicz embedding special intro}
Assume \eqref{kernel compare}, \eqref{kernel levy}, $J=\infty$, and $T_j$ satisfies \eqref{T doubleing} for every $r_0>0$ with the same $C_T\geq1$, $\gamma\in(0,1)$. Then there is $\Phi_{\infty}:[0,\infty)\to[0,\infty)$ behaving like $\Phi$ in the sense that $\Phi_{\infty}(t)/\Phi(t)\to 1$ for $t\to\infty$ and $C>0$ such that
$$
\cE(u,u)\geq C\,\|u\|_{L^{\Phi}(\R^N)}^{2}\qquad\text{for all }u\in D(\R^N).
$$
\end{thm}

For a discussion on why such a statement cannot be true if $J$ is finite, see Remark \ref{remark bounded support}.\ref{J finite} below.

\paragraph{Outline of the paper} In Subsection \ref{sec:examples} below, we state explicit computations on the involved quantities to exemplify our results for the examples of the fractional, logarithmic, and fractional logarithmic Laplacian. We moreover explain the applications to more general type of kernels. In Section \ref{sec:prem}, we collect the main definitions and relations for the function spaces used throughout. In Subsection \ref{subsection constructions} we construct $\Phi$ explicitly with its properties. In Section \ref{sec:embedding} we give the proofs to Theorem \ref{thm intro} (see Theorem \ref{orlicz embedding} for part 1, Corollary \ref{compact} for part 2 and Theorems \ref{sharp-compact} and \ref{thm:opti-cts} for part 3) and Theorem \ref{orlicz embedding special intro} (see Corollary \ref{orlicz embedding special}). We emphasize that though all the embedding results contain rather explicit constants and we claim optimality of our embeddings with respect to the growth behavior of $\Phi$, we do not claim optimality of the constants in these estimates. Finally, in Section \ref{sec:bounded} we give the proof of a generalized version to Theorem \ref{thm intro bdd}, (see Theorem \ref{thm bdd}).

\subsection{Examples}\label{sec:examples}
Throughout $B_r(x)$ denotes the open ball at $x\in \R^N$ with radius $r>0$ and $\omega_{N}$ denotes the $(N-1)$-dimensional volume of the unit sphere in $\R^N$. Moreover, we let $B_r:=B_r(0)$.

\paragraph{The fractional Laplacian} The fractional Laplacian, for $s\in(0,1)$, has the integral representation
$$
(-\Delta)^su(x)=C_{N,s}\lim_{\eps\to0^+}\int_{\R^N\setminus B_{\eps}(x)}\frac{u(x)-u(y)}{|x-y|^{N+2s}}\, dy
$$
for some normalization constant $C_{N,s}>0$ such that the associated Fourier symbol is $|\cdot|^{2s}$. For the purpose of the computations we may put this constant $=1$. Then, $k(x,y)=j(x-y)=|x-y|^{-N-2s}$ and direct computation yields, see also Example \ref{examples}.\ref{ex1}
$$
T_j(r)=\Big(\frac{N}{\omega_N}\Big)^{\frac{2s}{N}+1}\frac{N}{2s}r^{-\frac{2s}{N}}\quad\text{for $r>0$.}
$$
In particular, $T_j$ satisfies \eqref{T doubleing intro} and the hypothesis case 2 of Theorem \ref{thm intro bdd} with $\gamma=\beta=\frac{2s}{N}$, $C_T=1$ and $r_0>0$ arbitrary if and only if $2s<N$. Moreover, it follows that in this case we have $\Phi(t)=Ct^{\frac{2N}{N-2s}}$ for some constant $C=C(N,s)>0$, see Example \ref{examples2} and the boundedness result to problem \eqref{main prob} with $\op=(-\Delta)^s$ applies to any Carath\'eodory function $f:\Omega\times \R\to\R$ such that
$$
|f(x,t)|\leq  K(1+ |t|^{\frac{N+2s}{N-2s}}) \qquad \text{for all $t\in \R$ and almost every  $x \in \Omega$}
$$
recovering the known critical case from the introduction.

\paragraph{The logarithmic Laplacian}
In \cite{CW19}, the authors introduced the so-called \textit{Logarithmic Laplacian}, $L_{\Delta}$, which is the formal derivative of the fractional Laplacian $(-\Delta)^s$ and $s=0$. Through the Fourier symbols, it follows that $L_{\Delta}$ has the Fourier symbol $2\ln|\cdot|=\frac{d}{ds}|\cdot|^{2s}$ and can also be represented through its integral representation $L_{\Delta}u(x)$, which, for a Dini continuous, compactly supported $u:\R^N\to\R$ and $x \in \R^N$, is given by
\begin{align}\label{integral rep_log}
    L_{\Delta}u(x)=C_N \text{P.V.}\int_{B_1(x)}\frac{u(x)-u(y)}{|x-y|^N}\, dy-C_N\int_{\R^N\setminus B_1(x)}\frac{u(y)}{|x-y|^{N}}\, dy+\rho_N u(x).
\end{align}
Here,
\begin{align*}
    C_N=\frac{\Gamma(\frac{N}{2})}{\pi^{\frac{N}{2}}}=\frac{2}{\omega_{N}}\quad\text{and} \quad \rho_N=2 \log 2+\psi(\frac{N}{2})-\gamma,
\end{align*}
  where $\gamma=-\Gamma'(1)$ is the Euler-Mascheroni constant, and $\psi=\frac{\Gamma'}{\Gamma}$ is the Digamma function. For the details we refer to \cite{CW19}.

In view of Theorem \ref{thm intro}, we have $h=C_N|\cdot|^{-N}1_{\R^N\setminus B_1}\in L^{\infty}(\R^N)$ so that $h\ast u$ is well-defined and bounded for $u\in L^2(\Omega)$. Moreover, $k(x,y)=j(x-y)$ with $j(z)=C_N|z|^{-N}1_{B_1}(z)$. With $J:=|B_1|>0$, it follows that
$$
T_j(r)=\frac{2}{N}\ln\Big(\frac{J}{r}\Big)1_{[0,J]}(r)\quad\text{for $r>0$,}
$$
see Example \ref{examples}.\ref{ex2} below. In particular, $T_j$ satisfies \eqref{T doubleing} for any $\gamma\in(0,1)$ with $C_T=1$ and $r_0=Je^{-1/\gamma}$, i.e. we are in case (a) of Theorem \ref{thm intro}.2. From Examples \ref{examples2} it follows that
\begin{equation}\label{limiting log behave phi}
\Phi(t)=\frac{4}{N}t^2\ln(t)\big(1+o(1)\big)\quad\text{for $t\to\infty$}
\end{equation}
and $\Phi(t)\asymp t^2$ for $t$ small. In particular, it also holds $\Phi(t)\asymp t^2\ln(e+t)$ (with constants depending on $N$), so that Theorem \ref{thm intro} recovers the result in \cite[Theorem 3.6]{AGV25}. As an immediate application of Theorem \ref{thm intro}.2 we have the following.

\begin{cor}\label{main thm log}
Let $\Omega\subset \R^N$ be an open, bounded set and let $f:\Omega\times \R\to\R$ be a Carath\'eodory function satisfying that there is $K,\mu>0$ such that
$$
|f(x,t)|\leq K +\mu |t|\cdot|\ln |t||\quad\text{for almost every $x\in \Omega$ and all $t\in \R$.}
$$
If $\mu<\frac{4}{N}$, then any solution to the problem
$$
L_{\Delta}u=f(x,u)\quad\text{in $\Omega$}\qquad \text{with $ u$ bounded in  $\R^N\setminus \Omega$}
$$
belongs to $L^{\infty}(\Omega)\cap C(\Omega)$. Moreover, if $\Omega$ satisfies an exterior uniform sphere condition, then $u\in C(\overline{\Omega})$ and there is a $C>0$ such that 
\[
|u(x)| \leq C \ell^\frac{1}{2}(\dist(x, \partial \Omega)) \quad \text{where}  \quad \ell(r):= \frac{1}{|\ln(\min\{r,0.1\})|}.
\]
\end{cor}

We emphasize that the main contribution of the present work is the boundedness statement in Corollary \ref{main thm log}. Having bounded solutions, the continuity and boundary estimates follows from the works \cite{JKW23,CLS24,HSLRS25}. For other works related to Logarithmic Laplacian, we refer the reader to \cite{AS23, AT26, ATV26, FS25, FJ23, FJW22, HS22, JSW20, JSW25}.\\
\begin{remark}
We close this example with two remarks:
\begin{enumerate}
    \item Firstly, let us emphasize that if, for some $\beta\in(0,1)$, we have $|f(x,t)|\leq K +\mu |t||\ln |t||^{\beta}$ for almost every $x\in \Omega$ and all $t\in \R$, then $\mu$ can be arbitrarily large.
\item Secondly, we emphasize that the factor $\mu$ can be seen as a critical threshold since for $\mu>\frac{4}{N}$ there are unbounded solutions to this problem:\\
Note that it holds $(-\Delta)^s|x|^{-a}=c|x|^{-a-2s}$ for some constant $c$ and $x\mapsto |x|^{-a}$ belongs locally to $D(\R^N)$ if and only if $a<\frac{N-2s}{2}$. Differentiating this equality at $s=0^+$ yields 
$$
L_{\Delta}|x|^{-a}=(\frac{2}{a}\ln |x|^{-a}+C_a)|x|^{-a} \quad\text{in $\R^N\setminus\{0\}$ for $a<\frac{N}{2}$}
$$
with some constant $C_a$. In particular, for $\mu>\frac{4}{N}$ there are unbounded solutions to the right-hand side with respective growth in e.g. $\Omega=B_1$ after adjusting suitably in a smooth way the boundary data. We also emphasize that this critical growth at the \textit{threshold factor} $\frac{4}{N}$ is also appearing in the associated Sobolev embedding through Theorem \ref{thm intro}.1 in view of the limiting behavior of $\Phi$ in \eqref{limiting log behave phi}.
\end{enumerate}
\end{remark}

\paragraph{The fractional logarithmic Laplacian}

Consider $j(z) = C_{N,s} |z|^{-N-2s} \ln(|z|^{-1}) 1_{B_1(0)}$ with $C_{N,s} = s 2^{2s} \pi^{\frac{-N}{2}} \frac{\Gamma\left(\frac{N+2s}{2}\right)}{\Gamma\left(1-s\right)}$ and $s \in (0,1)$. This kernel corresponds to the principle part of the fractional-Logarithmic Laplacian $(-\Delta)^{s+\log}$, which can be seen as the derivative of $(-\Delta)^s$ at some $s\in(0,1)$, see \cite{CCH26}. Again, $J=|B_1| = \frac{\omega_N}{N}$, and  
\[
T_j(r) = 
\frac{C_{N,s}\omega_N}{4s^2}
\left[
\left(\frac{\omega_N}{Nr}\right)^{\frac{2s}{N}}
\left(\frac{2s}{N}\log\frac{\omega_N}{Nr}-1\right)
+1
\right] 1_{[0,J)}(r).
\]
In particular, if $2s<N$, then $T_j$ satisfies \eqref{T doubleing} for any $\gamma\in(\frac{2s}{N},1)$ with $C_T=2$, $r_0=Je^{-NL_0}$, and $L_0= \max\{\frac{1}{s}, \frac{1}{N\gamma-2s}\}$.
Moreover, the hypothesis case 2 of Theorem \ref{thm intro bdd} is satisfied  e.g. with $\beta=\frac{s}{N}$. Hence, the optimal growth on $f$ in Theorem \ref{thm intro bdd} is given by
$$
|f(x,t)|\leq K\Big(1+|t|^{\frac{N+2s}{N-2s}} (\ln|t|)^\frac{N}{N-2s}\Big)\quad\text{for a.e. $x\in \Omega$, $t\in \R$}
$$
for some $K>0$. In that case, any solution $u\in D(\Omega)$ of $(-\Delta)^{s+\log}u=f(x,u)$ in $\Omega$ is bounded. \\ Concerning more general right-hand sides in $L^p$, the author in \cite{C26} studies properties of solutions and associated embeddings in terms of logarithmic Bessel spaces. Our Theorem \ref{thm intro} yields the following embedding for $\Omega\subset \R^N$ open and bounded: $D(\Omega)$ is continuously embedded into $L^{\Phi}(\Omega)$ where
$$ \Phi(t)=|t|^{\frac{2N}{N-2s}} (\ln(t))^\frac{N}{N-2s}\quad\text{for $t$ large enough.}
$$ 

\paragraph{Other type of operators}
We emphasize that if $C$ is a symmetric cone with vertex in $0$ and $j$ is radial, then for the kernel $\tilde{j}=1_Cj$ the function $T_{\tilde{j}}$ is comparable to $T_j$. Through this, all mentioned results for the previous radial cases are also true to such anisotropic versions of the previous kernels. We emphasize moreover that our results also apply to non-translational invariant problems, whenever there is at least a comparability to $j$ in view of assumption \eqref{kernel compare}.\\
Finally, we emphasize (again) that assumption \eqref{kernel levy} is the least assumption to embed $D(\Omega)$ into any space better than $L^2(\Omega)$. Hence assumption \eqref{T doubleing} remains and cannot completely be dropped in view of the supercritical case even for the classical Sobolev embedding when $N\leq 2$ or, more generally, in the fractional Sobolev embedding when $N\leq 2s$. In Remark \ref{final remarks} we expand on this discussion and give an example which fails \eqref{T doubleing} for any $\gamma>0$.

\section{Preliminaries}\label{sec:prem}
Throughout the manuscript, $k:\R^N\times\R^N\to[0,\infty]$ denotes a measurable, symmetric function, which we refer to as \textit{kernel function}. Our main results aim at controlling the diagonal of $k$. For this, we assume that there is an even measurable function $j:\R^N\to[0,\infty]$ and some $\Lambda\geq 1$ such that \eqref{kernel compare} and \eqref{kernel levy} are satisfied.\\
Consider the bilinear form $\cE$ as defined in \eqref{defi bilinear} and note that $\op$ as defined in \eqref{defi op}
is well-defined for $u \in C_c^2(\mathbb{R}^N)$, $x\in \R^N$ and satisfies
\[
 \op u \in C(\mathbb{R}^N) \quad \text{and} \quad \langle \op u, v \rangle_{L^2(\R^N)} = \cE(u,v) \quad \text{for all} \ u, v \in  C_c^2(\mathbb{R}^N).
\]
For $\Omega\subset \R^N$ open, recall the form domain $D(\Omega)$ of $\cE$ defined in \eqref{defi space1} and note that this space is a Hilbert space with scalar product
$$
(u,v)\mapsto \int_{\Omega} u(x)v(x)\, dx+\cE(u,v).
$$
If $|\Omega|<\infty$ then, see e.g. \cite[Lemma 2.7]{FKV15}, \cite[Proposition 1.7]{JW20},
\begin{equation}\label{poincare basis}
\lambda_{1,k}(\Omega):=\inf_{\substack{u\in D(\Omega)\\ u\neq 0}}\frac{\cE(u,u)}{\|u\|_{L^2(\Omega)}^2}>0,
\end{equation}
{\it i.e.} $\cE$ induces an equivalent scalar product $
(u,v)\mapsto \cE(u,v)
$ and norm $\|u\|=\sqrt{\cE(u,u)}$. Moreover, the embedding $D(\Omega)\hookrightarrow L^2(\Omega)$ is compact, see e.g. \cite{CdP18,JW20}.

We also use the energy space $V(\Omega)$ defined in \eqref{defi space2} and put
$$
\rho(u,\Omega):=\int_{\Omega}\int_{\R^N}(u(x)-u(y))^2k(x,y)\, dxdy.
$$
As mentioned in the introduction, $\cE$ is well-defined on $D(\Omega)\times V(\Omega)$ see e.g. \cite[Lemma 3.1]{JW19} and, for $U\subset \Omega\subset \R^N$, we have
$$
D(U)\subset D(\Omega)\subset D(\R^N)\subset V(\R^N)\subset V(\Omega)\subset V(U).
$$
We use the following property for functions of $V(\Omega)$.
\begin{lem}\label{cut}
Let $u\in V(\Omega)$ with $u\leq \tau$ in $\R^N\setminus \Omega$. Then, for every $t\geq \tau$ it holds 
$$
v_t:=(u-t)^+\in D(\Omega)\quad\text{ and }\quad \cE(u,v_t)\geq \cE(v_t,v_t).
$$
\end{lem}
\begin{proof}
Note that $h^{\pm}\in V(\Omega)$ for any $h\in V(\Omega)$, and 
$$
\cE(g,h)\leq 0,\quad \text{if $g\in V(\Omega)$, $h\in D(\Omega)$ with $g,h\geq0$ and $gh\equiv 0$,}
$$ 
see e.g. \cite{FKV15,JW19,JW20}. Consequently, for any $u\in V(\Omega)$
\begin{align*}
\rho(u,\Omega)&=\rho(u-t,\Omega)\\
&=\rho(v_t,\Omega))+\rho((u-t)^-,\Omega)\\
&\qquad -2\int_{\Omega}\int_{\R^N}((u(x)-t)^--(u(y)-t)^-)(v_t(x)-v_t(y))k(x,y)\, dxdy\\
&\geq \rho(v_t,\Omega),
\end{align*}
where the latter follows since $(u-t)^-v_t\equiv0$ and $\rho((u-t)^-,\Omega)\geq0$. Note that it holds
\begin{align*}
\int_{\Omega}(v_t(x))^2\int_{\R^N\setminus \Omega}k(x,y)\, dydx&=\int_{\Omega}\int_{\R^N\setminus \Omega}(v_t(x)-v_t(y))^2k(x,y)\, dy\leq \rho(v_t,\Omega),
\end{align*}
using that $v_t\equiv 0$ in $\R^N\setminus \Omega$. In particular, it follows that
\begin{align*}
\cE(v_t,v_t)&=\frac12\rho(v_t,\Omega)+\frac12\int_{\R^N\setminus \Omega}\int_{\R^N}(v_t(x)-v_t(y))^2k(x,y)\, dxdy\\
&=\frac12\rho(v_t,\Omega)+\frac12\int_{\R^N\setminus \Omega}\int_{\Omega} v_t(x)^2k(x,y)\, dxdy\leq \rho(v_t,\Omega)\leq \rho(u,\Omega).
\end{align*}
Therefore, $v_t\in D(\Omega)$. Similarly, we have 
$$
\cE(u,v_t)=\cE(u-t,v_t)=\cE(v_t,v_t)-\cE((u-t)^-,v_t)\geq \cE(v_t,v_t).
$$
This shows the claim.
\end{proof}

\subsection{Measuring the kernel}\label{subsection constructions}

In our general setting, we need to extrapolate properties of the singularity of the kernel $j$ through integration. For this, let throughout $j:\R^N\to[0,\infty]$ be a measurable function, which satisfies \eqref{kernel levy}.
For $r>0$, let
$$
j^{\ast}(r)=\inf\left\{t\geq 0\;:\; |\{j>t\}|\leq r\right\}
$$
denote the one-dimensional decreasing rearrangement of $j$. Let
\begin{equation}\label{defi omega n}
J:=|\{j>0\}|\in(0,\infty]\quad\text{and denote by}\quad \omega_N=\frac{2\pi^{N/2}}{\Gamma(N/2)}
\end{equation}
the measure of the $N-1$-dimensional unit sphere as in Section \ref{sec:examples}. Note that since $\min\{1,|\cdot|^2\}j\in L^1(\R^N)$, we have 
$$
j^{\ast}(r)<\infty\quad\text{for $r>0$ and}\quad \lim_{r\to0^+}j^{\ast}(r)=\infty.
$$
Crucial in our analysis are the functions measuring the concentration of $j$ at its singularity. Namely, we recall from the introduction the  \textit{concentration energy scale}
\begin{equation}\label{defi Q}
Q_j:(0,\infty)\to [0,\infty),\quad Q_j(r)=\int_{\R^N}\min\left\{1,\frac{|z|^2}{r^2}\right\} j(z)\, dz
\end{equation}
and the \textit{concentration mass}
\begin{equation}\label{defi T}
T_j:(0,\infty)\to[0,\infty),\quad T_j(r)=\int_r^{\infty}j^{\ast}(t)\, dt.
\end{equation}
Clearly, $Q_j$ and $T_j$ are well-defined and we extend both objects by the value $Q_j(0):=\infty$ and $T_j(0):=\infty$.

\begin{lem}\label{tail}
In addition to the above, let $k$ and $\Lambda\geq1$ be as in \eqref{kernel compare}. Then for every
measurable $E\subset\R^N$ and every $x\in\R^N$
$$
\int_{\R^N\setminus E}k(x,y)\,dy\;\geq\;\Lambda^{-1}\,T_j(|E|).
$$
In particular, $T_j(|B_r|)\leq\int_{\R^N\setminus B_r}j(z)\,dz$ for all $r>0$.
\end{lem}

\begin{proof}
Fix $x$ and put $f:=j(x-\cdot)$. Since $y\mapsto x-y$ is measure preserving, $f$ and $j$ are equimeasurable, so
$f^{\ast}=j^{\ast}$ and $\int_{\R^N}\Psi(f)\,dy=\int_0^\infty\Psi(j^{\ast}(t))\,dt$ for every measurable
$\Psi:[0,\infty]\to[0,\infty]$ with $\Psi(0)=0$. Let $\sigma:=|E|$.
If $\sigma=0$, then $\int_{\R^N\setminus E}f\,dy=\int_{\R^N}j\,dz=\infty$ by \eqref{kernel levy}. If $\sigma\geq J$,
then by definition $T_j(\sigma)=0$ and there is nothing to prove. Let $0<\sigma<J$ and $\lambda:=j^{\ast}(\sigma)\in(0,\infty)$.
Since $j^{\ast}$ is nonincreasing, $j^{\ast}\geq\lambda$ on $(0,\sigma)$ and $j^{\ast}\leq\lambda$ on $(\sigma,\infty)$, hence
$$
\int_{\R^N}\min\{f,\lambda\}\,dy=\int_0^\infty\min\{j^{\ast}(t),\lambda\}\,dt=\lambda\sigma+T_j(\sigma)<\infty .
$$
Consequently
\begin{align*}
\int_{\R^N\setminus E}f\,dy&\geq\int_{\R^N\setminus E}\min\{f,\lambda\}\,dy
=\int_{\R^N}\min\{f,\lambda\}\,dy-\int_E\min\{f,\lambda\}\,dy\\
&\geq\lambda\sigma+T_j(\sigma)-\lambda\sigma=T_j(\sigma).
\end{align*}
The claim follows from $k(x,y)\geq\Lambda^{-1}j(x-y)$. The last assertion is the case $\Lambda=1$, $k(x,y)=j(x-y)$,
$x=0$, $E=B_r$, using that $j$ is even.
\end{proof}

In what follows, we continue to assume that there is a measurable map $k:\R^N\times \R^N\to[0,\infty]$ and $\Lambda\geq 1$ such that \eqref{kernel compare} is satisfied, although $k$ will not play a particular role in the remainder of this section; the value $\Lambda$ will appear solely to apply our statements later directly the function space $D(\Omega)$, which is defined through $k$.

\begin{lem}\label{basic properties of functions}
Let $Q_j$, $T_j$, and $J$ as above. 
\begin{enumerate}
\item The function $Q_j$ satisfies, for $0<r<t$,
$$
Q_j(t)<Q_j(r)\leq \frac{t^2}{r^2}Q_j(t), \quad \lim_{r\to 0^+}Q_j(r)=\infty,\quad\text{and}\quad \lim_{r\to \infty}Q_j(r)=0.
$$
\item The function $T_j$ is convex and non-increasing with
$$
\lim_{r\to 0^+}T_j(r)=\infty,\quad \lim_{r\to J}T_j(r)=0,\quad\text{and}\quad T_j(|B_r|)\leq \int_{\R^N\setminus B_r}j(z)\, dz\leq Q_j(r).
$$
Moreover, $T_j|_{(0,J)}$ is strictly decreasing and $T_j\equiv 0$ on $[J,\infty)$.
\end{enumerate}
\end{lem}
\begin{proof}
For 1.: Let $0<r<t$. Then
$$
\frac{1}{t^2}\int_{B_t\setminus B_r}|z|^2j(z)\, dz\leq \int_{B_t\setminus B_r}j(z)\, dz\leq \frac{1}{r^2}\int_{B_t\setminus B_r}|z|^2j(z)\, dz.
$$
Moreover, by \eqref{kernel levy}, $\int_{B_r}|z|^2j(z)\,dz>0$. Hence
\begin{align*}
Q_j(r)&>\frac{1}{r^2}\int_{B_r}|z|^2j(z)\, dz+\frac{1}{t^2}\int_{B_t\setminus B_r}|z|^2j(z)\, dz+\int_{\R^N\setminus B_t}j(z)\, dz=Q_j(t)
\end{align*}
and
\begin{align*}
Q_j(r)&\leq \frac{1}{r^2}\int_{B_t}|z|^2j(z)\, dz+\int_{\R^N\setminus B_t}j(z)\, dz\leq \frac{t^2}{r^2}Q_j(t).
\end{align*}
Finally, the limit property follows directly from \eqref{kernel levy}.\\
For 2.: This follows immediately from the definition, \eqref{kernel levy}, and Lemma \ref{tail}.
\end{proof}
Next, we recall the scaling property of $T_j$ that serves as a key assumption in our analysis from the introduction:
\begin{equation}\label{T doubleing}
\tag{$A_{T_j}$}
\begin{split}
\text{There is $r_0\in(0,J)$}, & \text{ $C_T\geq 1$,} \text{ and $\gamma\in(0,1)$ such that}\\
&
\qquad 
T_j(r)\leq C_T \left(\frac{t}{r}\right)^{\gamma}T_j(t)\quad\text{for $0<r\leq t\leq r_0$.}
\end{split}
\end{equation}

%
%

\begin{example}\label{examples}
To exemplify the key objects in our analysis, we extend here the computations to the examples of Section \ref{sec:examples} in the introduction.
\begin{enumerate}
\item\label{ex1} For $s\in(0,1)$, consider $j(z)=|z|^{-N-2s}$, which is the kernel representing up to a constant the kernel for the fractional Laplacian. Then we have $J=\infty$ and, for $r>0$,
$$
Q_j(r)=\frac{\omega_N}{r^2}\int_{0}^rt^{1-2s}\, dt+\frac{\omega_N}{2s}t^{-2s}=\frac{\omega_N}{2s(1-s)}r^{-2s}.
$$
Moreover, since $j^{\ast}(r)=(r\omega_N/N)^{-1-\frac{2s}{N}}$,
$$
T_j(r)=\Big(\frac{N}{\omega_N}\Big)^{\frac{2s}{N}+1}\frac{N}{2s}r^{-\frac{2s}{N}}.
$$
Hence, in particular $T_j$ satisfies \eqref{T doubleing} with $C_T=1$ and $\gamma=\frac{2s}{N}$ if and only if $2s<N$.
\item\label{ex2} Consider $j(z)=C_N1_{B_1}(z)|z|^{-N}$ with $C_N=\frac{2}{\omega_N}$, which corresponds to the kernel for the principle part of the logarithmic Laplacian. Then $J=|B_1|=\omega_N/N$, and for $r\leq 1$,
$$
Q_j(r)=\frac{2}{r^2}\int_0^rt\, dt+2\int_{r}^1t^{-1}\, dt=1-2\ln(r)
$$
and $Q_j(r)=1$ for $r>1$. Moreover, $j^{\ast}(r)=\frac{2}{Nr}1_{[0,J)}(r)$ and thus
$$
T_j(r)=\frac{2}{N}\int_{r}^{\max\{J,r\}}t^{-1}\, dt=\frac{2}{N}\ln\Big(\frac{J}{r}\Big)1_{[0,J]}(r).
$$
In particular, $T_j$ satisfies \eqref{T doubleing} for any $\gamma\in(0,1)$ with $C_T=1$ and $r_0=Je^{-1/\gamma}$.
\item\label{ex3} Consider $j(z) = C_{N,s} |z|^{-N-2s} \ln(|z|^{-1}) 1_{B_1(0)}$ with $C_{N,s} = s 2^{2s} \pi^{\frac{-N}{2}} \frac{\Gamma\left(\frac{N+2s}{2}\right)}{\Gamma\left(1-s\right)}$ and $s \in (0,1)$. This kernel corresponds to the principle part of the fractional-Logarithmic Laplacian $(-\Delta)^{s+\log}$. Then $J=|B_1| = \frac{\omega_N}{N}$, and for $r \leq 1$ 
\[
Q_j(r)=C_{N,s}\omega_N \left(
\frac{r^{-2s}\log(1/r)}{2s(1-s)}
+\frac{(2s-1)r^{-2s}}{4s^2(1-s)^2}
+\frac{1}{4s^2}\right),
\]
and $Q_j(r) = C_{N,s}\omega_N \frac{1}{4(1-s)^2r^2}$ for $r>1$. Moreover, $j^*(r)= \frac{C_{N,s}}{N}
\left(\frac{\omega_N}{Nr}\right)^{1+\frac{2s}{N}}
\log\frac{\omega_N}{Nr} 1_{[0,J)}(r).$
Consequently,
\[
T_j(r) = 
\frac{C_{N,s}\omega_N}{4s^2}
\left[
\left(\frac{\omega_N}{Nr}\right)^{\frac{2s}{N}}
\left(\frac{2s}{N}\log\frac{\omega_N}{Nr}-1\right)
+1
\right] 1_{[0,J)}(r).
\]
In particular, $T_j$ satisfies \eqref{T doubleing} for any $\gamma\in(\frac{2s}{N},1)$, $N>2s$ with $C_T=2$, $r_0=Je^{-NL_0}$, and $L_0= \max\{\frac{1}{s}, \frac{1}{N\gamma-2s}\}$.
\end{enumerate}
\end{example}

The following remark gives a sufficient condition to guarantee that $T_j$ satisfies \eqref{T doubleing}.
\begin{remark}
If there exist $r_0>0$ and $\gamma\in(0,1)$ such that
$$
rj^{\ast}(r)\leq \gamma T_j(r)\quad\text{for $r\in(0,r_0]$.}
$$
Then $T_j$ satisfies \eqref{T doubleing} with $C_T=1$ and this choice of $\gamma$ and $r_0$. Indeed, for almost every $r>0$, we have
$$
\frac{d}{dr}\Big( r^{\gamma} T_j(r)\Big)=\gamma r^{\gamma-1}T_j(r)-r^{\gamma} j^{\ast}(r)=r^{\gamma-1}(\gamma T_j(r)-rj^{\ast}(r))\geq 0.
$$
\end{remark}

\begin{lem}\label{lem Phi}
Define $G,F:(0,\infty)\to [0,\infty)$ by
\begin{equation}\label{defi G}
G(r)=\Lambda^{-1}\int_0^rT_j(t)\, dt=\Lambda^{-1}\int_0^{\infty}\min\{r,t\}j^{\ast}(t)\, dt\quad\text{and}\quad F(r)=\frac{G(r)}{r}.
\end{equation}
Assume \eqref{T doubleing} is satisfied with $C_T>0$, $\gamma\in(0,1)$, and $0<r_0<J=|\{j>0\}|$. Let $t_0:=G(r_0)^{-\frac12}$. Then the following are true.
\begin{enumerate}
\item $G$ is well-defined, concave, and nondecreasing. Moreover, $G|_{(0,J)}$ is strictly increasing and for $0<r\leq t\leq r_0$ we have
$$
G(r)\leq C_T\Big(\frac{r}{t}\Big)^{1-\gamma}G(t).
$$
\item $F$ is well-defined, nonincreasing, and continuous.
\end{enumerate}
Hence, we may define
\begin{equation}\label{defi Phi}
\Phi:[0,\infty)\to[0,\infty),\quad \Phi(t)=\left\{\begin{aligned} & \frac{1}{G^{-1}(t^{-2})} && \text{for $t>t_0$;}\\
& F(r_0)t^2 && \text{for $0\leq t\leq t_0$.}
\end{aligned}\right.
\end{equation}
It follows that $\Phi$ is continuous and strictly increasing, and we have
$$
\frac{\Phi(t)}{t^2}=F(G^{-1}(t^{-2})) \quad\text{for $t>t_0$.}
$$
Moreover, with $q:=1-\gamma$,
\begin{enumerate}
\setcounter{enumi}{2}
\item $t\mapsto\Phi(t)/t^{2}$ is nondecreasing on $(0,\infty)$ and bounded below by $F(r_0)$. In particular
$\Phi(\theta t)\geq\theta^{2}\Phi(t)$ for $\theta\geq1$, $t\geq0$, and $\Phi(t)\to\infty$ as $t\to\infty$.
\item $\Phi$ satisfies the doubling condition: $\Phi(2t)\leq K_\Phi\,\Phi(t)$ for all $t\geq0$ with
$K_\Phi:=4(4C_T)^{1/q}$.
\end{enumerate}
\end{lem}
\begin{proof}
For 1.: The first statements follow directly from the properties of $T_j$ by Lemma \ref{basic properties of functions}. For the last assertion, we use \eqref{T doubleing} to find for $0<r\leq t\leq r_0$
$$
G(r)=\frac{1}{\Lambda}\frac{r}{t}\int_0^tT_j(\frac{r}{t}\tau)\,d\tau\leq \frac{C_Tr}{\Lambda t} \Big(\frac{t}{r}\Big)^{\gamma}\int_0^tT_j(\tau)\, d\tau=C_T\Big(\frac{r}{t}\Big)^{1-\gamma} G(t).
$$
Now 2. follows immediately from the definition. The remaining properties concerning $\Phi$ now follow immediately by 1. and 2.\\
To show the statements 3. and 4., put $\rho(t):=G^{-1}(t^{-2})\in(0,r_0)$ for $t>t_0$ and $\rho(t):=r_0$ for $0<t\leq t_0$. Then $\rho$ is
nonincreasing, and $\Phi(t)/t^{2}=F(\rho(t))$ for all $t>0$: for $t>t_0$ this is $\frac{1}{\rho}=\frac{G(\rho)}{\rho}\,
t^{2}$, for $t\leq t_0$ it is the definition. Since $F$ is nonincreasing, 3.\ follows; $\Phi(t) \to\infty$ since
$\rho(t)\to0$.

For 4.: By 1., $G(\sigma)\leq C_T(\sigma/\tau)^{q}G(\tau)$ for $0<\sigma\leq\tau\leq r_0$. If $2t\leq t_0$, then
$\Phi(2t)=4\Phi(t)$. If $t>t_0$, apply this with $\sigma=\rho(2t)\leq\tau=\rho(t)$ and $G(\rho(2t))=\frac14G(\rho(t))$
to get $\rho(2t)\geq(4C_T)^{-1/q}\rho(t)$, i.e.\ $\Phi(2t)\leq(4C_T)^{1/q}\Phi(t)$. If $t\leq t_0<2t$, then
$G(\rho(2t))=\frac14t^{-2}\geq\frac14G(r_0)$, and the same estimate with $\tau=r_0$ gives
$\rho(2t)\geq(4C_T)^{-1/q}r_0$, hence $\Phi(2t)\leq(4C_T)^{1/q}/r_0$; on the other hand
$\Phi(t)=F(r_0)t^{2}\geq\frac{G(r_0)}{r_0}\cdot\frac{t_0^{2}}{4}=\frac{1}{4r_0}$.
\end{proof}

The function $\Phi$ in Lemma \ref{lem Phi} leads to a Young function for which we can defined an \textit{Orlicz space}. The goal of the next section will be to give an embedding of $D(\Omega)$ into this space. To make this more precise, we recall the explicit definition of Young function and Orlicz spaces. 

\begin{definition}
    A function $\Psi:[0,\infty) \to [0,\infty]$ is said to be a \textit{Young function} if it has the form 
    \[
    \Psi(t) = \int_0^t \psi(s) ~ds
    \]
for some non-decreasing, left-continuous function $\psi:[0,\infty) \to [0,\infty]$ which is neither identically equal to $0$ nor
to $\infty.$  
\end{definition}
Let $\Psi \colon [0,+\infty) \to [0,+\infty]$ be a Young function. The modular associated with $\Psi$ is defined as
	\begin{align*}
	\varrho_\Psi (u) = \int_\Omega \Psi(|u(x)|) ~dx.
	\end{align*}
The set
	\begin{align*}
		L^\Psi (\Omega) := \{ u:\Omega\to \R\,:\, \text{measurable with}\ \varrho_\Psi (\lambda u) < \infty \text{ for some } \lambda > 0 \}
\end{align*}
	equipped with the \textit{Luxemburg norm}
\begin{equation}\label{luxemburg}
		\|u\|_\Psi = \inf\bigg\{ \lambda > 0 \,:\, \varrho_\Psi \left( \frac{u}{\lambda} \right)  \leq 1 \bigg\}
\end{equation}
is a Banach space (see \cite[Theorem 3.3.7]{HH19}) and we refer to this space as \textit{$\Psi$-Orlicz space}.

\begin{lem}\label{phi is almost young}
In the setting of Lemma \ref{lem Phi}, let 
$$
\widetilde{\Phi}:[0,\infty)\to [0,\infty),\quad \widetilde\Phi(\tau):=\int_0^{\tau}\Phi(s)\,\frac{ds}{s}.
$$
Then $\widetilde{\Phi}$ is a Young function with
$\Phi(\tau/2)\leq\widetilde\Phi(\tau)\leq\Phi(\tau)$ for $\tau>0$. In particular,
$$
\|u\|_{L^{\widetilde\Phi}(\Omega)}\leq\|u\|_{L^{\Phi}(\Omega)}\leq2\|u\|_{L^{\widetilde\Phi}(\Omega)},
$$
where $\|\cdot\|_{L^\Phi(\Omega)}$ denotes the Luxemburg norm \eqref{luxemburg} for $\Phi$.
\end{lem}
\begin{proof}
  With Lemma \ref{lem Phi}, $\Phi(s)/s=s\cdot\Phi(s)/s^{2}$ is nondecreasing, continuous, tends to $0$ as $s\to0^+$, and to $\infty$ as $s\to\infty$; hence $\widetilde\Phi$ is a Young function. Moreover
$\widetilde\Phi(\tau)\geq\int_{\tau/2}^{\tau}\frac{\Phi(s)}{s}\,ds\geq\frac{\tau}{2}\cdot\frac{\Phi(\tau/2)}{\tau/2}$ and
$\widetilde\Phi(\tau)\leq\tau\cdot\frac{\Phi(\tau)}{\tau}$. The norm comparison follows directly from the definition of the Luxemburg norm.
\end{proof}
 
\begin{example}[Examples \ref{examples} continued]\label{examples2}
Following the examples given in Example \ref{examples} we find the following representations of $\Phi$ as defined in \eqref{defi Phi}:
\begin{enumerate}
\item For the kernel $j(z)=|z|^{-N-2s}$ with $2s<N$, we have $\Phi(t)=Ct^{\frac{2N}{N-2s}}$ for a constant $C=C(N,s)>0$.
\item The kernel $j(z)=C_N1_{B_1(0)}(z)|z|^{-N}$ yields $G(r)=\frac{2}{N}r(\ln(J/r)+1)$. Defining $\Phi$ as in \eqref{defi Phi} it holds, for $t\to\infty$,
$$
\Phi(t)=\frac{4}{N}t^2\ln(t)\big(1+o(1)\big).
$$
Moreover, by a limiting argument, we may put $r_0=J=\omega_N/N$ and then $t_0=\sqrt{N/(2J)}$. For this $t_0$ we also have the estimate
$$
\frac{2t^2}{N}\Big(1+\ln\big(\frac{2Jt^2}{N}\big)\Big)\leq \Phi(t)\leq \frac{4t^2}{N}\Big(1+\ln\big(\frac{4Jt^2}{N}\big)\Big)\quad\text{for $t\geq t_0$.}
$$
\item The kernel $j(z) = C_{N,s} |z|^{-N-2s} \ln(|z|^{-1}) 1_{B_1(0)}$ with $N>2s$ yields \[
G(r)
=
\frac{C_{N,s}\omega_N}{4s^2}\,r
\left[
1+
\left(\frac{\omega_N}{Nr}\right)^{\frac{2s}{N}}
\left(
\frac{2s}{N-2s}\log\frac{\omega_N}{Nr}
+
\frac{N(4s-N)}{(N-2s)^2}
\right)
\right],
\]
for $0<r<J$ and $G(r) = \frac{C_{N,s} \omega_N^2}{N(N-2s)^2}$ for $r \geq J$. Defining $\Phi$ as in \eqref{defi Phi} it holds, for $t\to\infty$,
$$
\Phi(t)\sim
\left[
\frac{C_{N,s}\omega_N N}
{s(N-2s)^2}
\left(\frac{\omega_N}{N}\right)^{\frac{2s}{N}}
\right]^{\frac{N}{N-2s}}
t^{\frac{2N}{N-2s}}
(\ln t)^{\frac{N}{N-2s}}.
$$
\end{enumerate}
\end{example}

The following technical comparison with $\Phi$ and $G$ will be helpful in our investigation of the Sobolev type embedding shown in the next section.

\begin{lem}\label{Phi vs G}
In the setting of Lemma \ref{lem Phi}, let $\sigma\in(0,r_0]$ and $s>0$ with $s^{2}G(\sigma)\leq1$. Then
$$
\sigma\,\Phi(s)\;\leq\;s^{2}\,G(\sigma).
$$
\end{lem}

\begin{proof}
If $s\leq t_0$, then $\Phi(s)=F(r_0)s^{2}\leq F(\sigma)s^{2}$ since $F$ is nonincreasing, and
$\sigma F(\sigma)=G(\sigma)$. If $s>t_0$, let $\rho:=G^{-1}(s^{-2})\in(0,r_0)$. Then $G(\sigma)\leq s^{-2}=G(\rho)$,
and since $G$ is strictly increasing on $(0,r_0]$, $\sigma\leq\rho$. Hence
$\Phi(s)=\frac1\rho=s^{2}F(\rho)\leq s^{2}F(\sigma)$.
\end{proof}

We close this section with a remark concerning the case, when the concentration energy scale $Q_j$ and the concentration mass $T_j$ can be put into relation. The attained estimate then allows us to show optimality of our results in the construction of $\Phi$.

\begin{lem}\label{lem:concentration-liminf}
   Assume $j$ satisfies \eqref{kernel compare} and \eqref{kernel levy} and let $Q_j$, $T_j$ be defined as in \eqref{defi Q}, \eqref{defi T} resp. Assume, in addition, that $T_j$ satisfies \eqref{T doubleing} with $C_T\geq 1$, $\gamma\in(0,1)$, and $r_0\in(0,J)$. Let $F$ and $G$ be defined as in Lemma \ref{lem Phi}, put $t_0=G(r_0)^{-1/2}$, and define
   \begin{equation}\label{defi F ast}
F_{\ast}:[0,\infty)\to [0,\infty),\quad F_{\ast}(t)=\left\{\begin{aligned} & F(G^{-1}(t^{-2})) && t>t_0;\\
& F(r_0) && 0\leq t\leq t_0.
\end{aligned}\right.
\end{equation}.
\begin{enumerate}
\item It holds $F_{\ast}$ is nondecreasing and bounded from below by $F(r_0)$.
\item Assume that
\begin{equation}\label{scale mass compare}
\liminf_{r\to 0^+}\frac{T_j(r^N)}{Q_j(r)}>0.
\end{equation}
Then, for every $\ell>0$, there exist constants
$r_2>0$ and $c_{j,\ell}>0$ such that
\begin{equation}\label{eq:concentration-liminf}
\frac{1}{Q_j(r)}
F_\ast\left(
\frac{\ell}{\sqrt{r^NQ_j(r)}}
\right)
\geq c_{j,\ell}
\qquad\text{for all }r\in(0,r_2).
\end{equation}
\end{enumerate}
\end{lem}
\begin{remark}\label{F ast and Phi}\hspace{1em}
\begin{enumerate}
\item The function $F_{\ast}$ in \eqref{defi F ast} in particular satisfies $\Phi(t)=t^2F_{\ast}(t)$ for $t\geq 0$ in view of Lemma \ref{lem Phi}.
\item Note that Lemma \ref{basic properties of functions} implies $T_j(|B_r|)=T_j(r^N|B_1|)\leq Q_j(r)$. Hence, by assumption \eqref{T doubleing} we have
$$
T_j(r^N)\leq \frac{C_T}{|B_1|^{\gamma}}T_j(|B_r|)\leq \frac{C_T}{|B_1|^{\gamma}} Q_j(r).
$$
In this way, assumption \eqref{scale mass compare} gives a two sided estimate, i.e., if this assumption holds, then there is $r_1,c>0$ such that it holds
\begin{equation}\label{scale mass compare2}
\frac{1}{c} T_j(r^N)\leq Q_j(r) \leq c T_j(r^N)\quad\text{for all $r\in(0,r_1)$.}
\end{equation}
\end{enumerate}
\end{remark}
\begin{proof}[Proof of Lemma \ref{lem:concentration-liminf}]
Statement 1. follows directly from Lemma \ref{lem Phi}.\\
For 2. Note that by definition of $G$, and by Lemmas \ref{basic properties of functions} and \ref{lem Phi} it holds
$$
G(r^N)\geq \frac{r^{N}}{\Lambda} T_j(r^N).
$$
Hence, \eqref{scale mass compare} implies the existence of some $r_1,c_1>0$ such that
\begin{equation}\label{extra as}
G(r^N) \geq c_1r^NQ_j(r)\quad\text{for all $r\in(0,r_1)$.}
\end{equation}
Next, put $H(r):=r^NQ_j(r)/\ell^2$. Note that by \eqref{extra as} and Lemma \ref{lem Phi}, we have
$$
H(r)=\frac{r^NQ_j(r)}{\ell^2}\leq \frac{1}{c_1\ell^2}G(r^N)\to 0\quad\text{for $r\to 0^+$}.
$$
Thus, we may fix $r_2\in(0,\min\{r_0,r_1\})$, depending in particular on $\ell$, such that
$$
H(r)<t_0^{-2}\quad\text{for all $r\in(0,r_2)$.}
$$
Then,
\begin{align}
\frac{1}{Q_j(r)}
F_\ast\left(
\frac{\ell}{\sqrt{r^NQ_j(r)}}\right)&=\frac{1}{Q_j(r)}
F_\ast\left(\frac{1}{\sqrt{H(r))}}\right) =\frac{F(G^{-1}(H(r)))}{Q_j(r)}\notag\\
&=\frac{H(r)}{G^{-1}(H(r))Q_j(r)}=\frac{r^N}{\rho_r\ell^2},\label{to be proven in this}
\end{align}
where we put $\rho_r:=G^{-1}(H(r))\in(0,r_0)$. If $\rho_r\leq r^N$, the claim follows directly from \eqref{to be proven in this} with $c_{j,\ell}=\ell^{-2}$. 
If otherwise $\rho_r>r^N$, then, by Lemma \ref{lem Phi}.1, using $r_2<r_0$,
\begin{align*}
c_1r^NQ_j(r)\leq G(r^N)&\leq C_T\left(\frac{r^N}{\rho_r}\right)^{1-\gamma}G(\rho_r) =C_T\left(\frac{r^N}{\rho_r}\right)^{1-\gamma} H(r)\\
&=C_T\left(\frac{r^N}{\rho_r}\right)^{1-\gamma} \frac{r^NQ_j(r)}{\ell^2}.
\end{align*}
This entails
$$
\rho_r\leq \left(\frac{C_T}{c_1\ell^2}\right)^{\frac{1}{1-\gamma}}r^N
$$
and the claim follows from \eqref{to be proven in this} with $c_{j,\ell}=\ell^{-2}\left(\frac{c_1\ell^2}{C_T}\right)^{\frac{1}{1-\gamma}}>0$.
\end{proof}

\begin{remark} Following the examples given in Example \ref{examples} and \ref{examples2}, it is easy to check that \eqref{scale mass compare} holds true in these three cases:
\begin{enumerate}
    \item For $j(z)=|z|^{-N-2s}$, where $0<s<1$, we have, for $r>0$,
\begin{align*}
Q_j(r) =\frac{\omega_N}{2s(1-s)}r^{-2s}\quad\text{and}\quad T_j(r)=\Big(\frac{N}{\omega_N}\Big)^{\frac{2s}{N}+1}\frac{N}{2s}r^{-\frac{2s}{N}}
\end{align*}
for an explicit constant $C=C(N,s)>0$. Hence
$$
\frac{T_j(r^{N})}{Q_j(r)}=(1-s)\Big(\frac{N}{\omega_N}\Big)^{\frac{2s}{N}}
$$
so that clearly \eqref{scale mass compare} is satisfied.
\item For $j(z)=C_N\mathbf{1}_{\{|z|\leq1\}}|z|^{-N}$ with $C_N=\frac{2}{\omega_N}$ we have for $r\in(0,\min \{J,1\}]$
\[
Q_j(r)=1-2\ln(r)\quad\text{and}\quad T_j(r)=\frac{2}{N}\ln(J/r).
\]
Hence,
$$
\frac{T_j(r^{N})}{Q_j(r)}=\frac{2\ln(J^{1/N})-2\ln(r)}{1-2\ln(r)}\to 1\quad\text{for $r\to 0^+$}
$$
so that \eqref{scale mass compare} is also satisfied in this case.
\item For $j(z) = C_{N,s} |z|^{-N-2s} \ln(|z|^{-1}) 1_{B_1(0)}$ with $N>2s$ we have for $r \in (0, \min\{1,J\})$
\[
Q_j(r)=C_{N,s}\omega_N \left(
\frac{r^{-2s}\log(1/r)}{2s(1-s)}
+\frac{(2s-1)r^{-2s}}{4s^2(1-s)^2}
+\frac{1}{4s^2}\right),
\] 
and
\[
T_j(r) = 
\frac{C_{N,s}\omega_N}{4s^2}
\left[
\left(\frac{\omega_N}{Nr}\right)^{\frac{2s}{N}}
\left(\frac{2s}{N}\log\frac{\omega_N}{Nr}-1\right)
+1
\right].
\]
Hence, 
\[
\frac{T_j(r^N)}{Q_j(r)} \to (1-s) |B_1|^\frac{2s}{N}\quad \text{as} \quad r \to 0^+ 
\]
and \eqref{scale mass compare} is also satisfied in this case.
\end{enumerate}
\end{remark}

\section{Embeddings of \texorpdfstring{$D(\Omega)$}{D(Omega)} and its sharpness} \label{sec:embedding}
\subsection{Continuous and compact embeddings}
In the following, we begin with the following type of Poincar\'e inequality.

\begin{lem}[Poincar\'e inequality, Lemma 2.7 \cite{FKV15}]\label{poincare}
Let $k$ and $j$ satisfy \eqref{kernel compare} and assume that $j$ does not vanish identically, i.e.,
\begin{equation}\label{eq:poincare}
\text{the set $\{z \in \R^N\::\: j(z)>0\}$ has positive Lebesgue measure, i.e. $J=|\{j>0\}|>0$.}
\end{equation}
Then (c.f. \eqref{poincare basis})
$$
\lambda_{1,k}(\Omega)=\inf_{\substack{u\in D(\Omega)\\ \|u\|_{L^2(\Omega)}=1}}\quad \iint_{\R^N\,\R^N}(u(x)-u(y))^2k(x,y)\ dxdy>0
$$
for every open bounded set $\Omega\subset \R^N$.
\end{lem}

In the following, let $k$ and $j$ be as in Section \ref{sec:prem} and satisfy, in particular, \eqref{kernel compare}-\eqref{kernel levy}, so that the assumption in Lemma \ref{poincare} is satisfied. 

\begin{thm}\label{orlicz embedding}
Assume $k$ and $j$ satisfy \eqref{kernel compare}, \eqref{kernel levy}, and let $T_j$ satisfy \eqref{T doubleing}
with $r_0\in(0,J)$, $C_T\geq1$, and $\gamma\in(0,1)$. Let $\Phi$ be given by \eqref{defi Phi}, put
$$
q:=1-\gamma,\qquad C_H:=\frac{C_T}{\big(1-2^{-q/2}\big)^{2}},
$$
and let $\Omega\subset\R^N$ be open.
\begin{enumerate}
\item If $|\Omega|\leq r_0$, then
$$
\cE(v,v)\;\geq\;\frac{1-\gamma}{2\,C_T\,C_H}\,\|v\|_{L^{\Phi}(\Omega)}^{2}\qquad\text{for all }v\in D(\Omega).
$$
\item If $|\Omega|<\infty$, then, with $\sigma_\star:=\min\{|\Omega|,r_0\}$ and $\lambda_1:=\lambda_{1,k}(\Omega)$ as in
\eqref{poincare basis},
$$
\cE(v,v)\;\geq\;\frac{1}{\Gamma_\Omega}\,\|v\|_{L^{\Phi}(\Omega)}^{2}\quad\text{for all }v\in D(\Omega),\qquad
\Gamma_\Omega:=\frac{4C_TC_H}{1-\gamma}+\frac{2C_T\,F(\sigma_\star)}{(1-2^{-q})\,\lambda_1}.
$$
\end{enumerate}
Here, $\|\cdot\|_{L^\Phi(\Omega)}$ is given by Lemma \ref{phi is almost young}, which also states that it is equivalent to the
Luxemburg norm of the Young function $[0,\infty)\ni \tau\mapsto \widetilde\Phi(\tau)=\int_0^{\tau}\Phi(t)\, \frac{dt}{t}$.
\end{thm}

In the proof of this theorem, we use the following combinatorial estimate to count the measures of the superlevel sets.

\begin{lem}\label{hardy}
Let $q\in(0,1]$, $C_T\geq1$ and let $(w_i)_{i\geq0}\subset(0,\infty)$ satisfy
$$
w_i\;\leq\;C_T\,2^{-(i-l)q}\,w_l\qquad\text{for all }0\leq l\leq i .
$$
Then, for every sequence $(\Delta_i)_{i\geq0}\subset[0,\infty)$,
$$
\sum_{i\geq0}w_i\Big(\sum_{l\leq i}\Delta_l\Big)^{2}\;\leq\;C_H\sum_{i\geq0}w_i\Delta_i^{2},
\qquad C_H=\frac{C_T}{\big(1-2^{-q/2}\big)^{2}} .
$$
\end{lem}

\begin{proof}
Put $\epsilon:=q/2$. By the Cauchy-Schwarz inequality,
$$
\Big(\sum_{l\leq i}\Delta_l\Big)^{2}
\leq\Big(\sum_{l\leq i}w_l\Delta_l^{2}\,2^{\epsilon l}\Big)
     \Big(\sum_{l\leq i}w_l^{-1}2^{-\epsilon l}\Big).
$$
The hypothesis gives $w_l^{-1}\leq C_T 2^{-(i-l)q}w_i^{-1}$, hence, substituting $l=i-m$,
$$
\sum_{l\leq i}w_l^{-1}2^{-\epsilon l}
\leq\frac{C_T}{w_i}\sum_{m\geq0}2^{-mq-\epsilon(i-m)}
=\frac{C_T\,2^{-\epsilon i}}{w_i}\sum_{m\geq0}2^{-m(q-\epsilon)}
=\frac{C_T\,2^{-\epsilon i}}{w_i\big(1-2^{-q/2}\big)} .
$$
Therefore
$$
w_i\Big(\sum_{l\leq i}\Delta_l\Big)^{2}
\leq\frac{C_T\,2^{-\epsilon i}}{1-2^{-q/2}}\sum_{l\leq i}w_l\Delta_l^{2}2^{\epsilon l},
$$
and summing over $i$ and interchanging the order of summation,
$$
\sum_{i\geq0}w_i\Big(\sum_{l\leq i}\Delta_l\Big)^{2}
\leq\frac{C_T}{1-2^{-q/2}}\sum_{l\geq0}w_l\Delta_l^{2}2^{\epsilon l}\sum_{i\geq l}2^{-\epsilon i}
=\frac{C_T}{\big(1-2^{-q/2}\big)^{2}}\sum_{l\geq0}w_l\Delta_l^{2}. 
$$
\end{proof}

\begin{proof}[Proof of Theorem \ref{orlicz embedding}]
Since $\cE(|v|,|v|)\leq\cE(v,v)$ and $\|v\|_{L^\Phi(\Omega)}=\||v|\|_{L^\Phi(\Omega)}$, we may assume
$0\leq v\in D(\Omega)$ with $e:=\cE(v,v)\in(0,\infty)$. Let $v^{\ast}$ be the decreasing rearrangement of $v$,
$\mu(s):=|\{v>s\}|$, and
$$
\sigma_i:=2^{-i}\sigma_\star,\qquad\theta_i:=v^{\ast}(\sigma_i),\qquad\Delta_i:=\theta_{i+1}-\theta_i\geq0,\qquad
w_i:=G(\sigma_i)\qquad(i\geq0),
$$
where $\sigma_\star:=|\Omega|$ in case 1. Then $\sigma_i\leq\sigma_\star\leq r_0<J$, and Lemma \ref{lem Phi}.1 gives
\begin{equation}\label{w decay}
w_i\leq C_T\,2^{-(i-l)q}\,w_l\qquad\text{for }0\leq l\leq i,
\end{equation}
so that Lemma \ref{hardy} applies to $(w_i)_i$. Moreover $\theta_{i+1}=\theta_0+\sum_{l\leq i}\Delta_l$, and
$\theta_0=v^{\ast}(|\Omega|)=0$ if $\sigma_\star=|\Omega|$.

\medskip\noindent\textit{Step 1 (energy from below).} For $a,b\geq0$,
$$
(a-b)^{2}=2\int_0^{\infty}\!\!\int_0^{\tau}\Big[1_{\{a\geq\tau\}}1_{\{b\leq s\}}+1_{\{b\geq\tau\}}1_{\{a\leq s\}}\Big]\,ds\,d\tau ,
$$
since for $a>b$ the first product is the indicator of the triangle $\{b\leq s<\tau\leq a\}$ and the second vanishes.
By the symmetry of $k$ and Fubini's theorem,
\begin{equation}\label{eq rearranging}
e=2\int_0^{\infty}\!\!\int_0^{\tau}\Big[\int_{\{v\geq\tau\}}\int_{\{v\leq s\}}k(x,y)\,dy\,dx\Big]\,ds\,d\tau .
\end{equation}
We restrict the $(s,\tau)$-integration to the pairwise disjoint triangles
$P_i:=\{(s,\tau):\theta_i\leq s<\tau\leq\theta_{i+1}\}$ of area $\Delta_i^{2}/2$. For $(s,\tau)\in P_i$:
\begin{itemize}
\item $s\geq\theta_i=v^{\ast}(\sigma_i)$ gives $\mu(s)\leq\sigma_i$, by right continuity of $\mu$. Lemma \ref{tail}
with $E=\{v>s\}$ and the monotonicity of $T_j$ give $\int_{\{v\leq s\}}k(x,y)\,dy\geq\Lambda^{-1}T_j(\sigma_i)$ for all $x$.
\item $\tau\leq\theta_{i+1}=v^{\ast}(\sigma_{i+1})$ gives $\mu(\lambda)>\sigma_{i+1}$ for $\lambda<\tau$, hence
$|\{v\geq\tau\}|\geq\sigma_{i+1}=\sigma_i/2$.
\end{itemize}
Therefore
$$
e\;\geq\;\frac{1}{2\Lambda}\sum_{i\geq0}\sigma_i\,T_j(\sigma_i)\,\Delta_i^{2}.
$$
Finally, \eqref{T doubleing} gives, for $\sigma\leq r_0$,
\begin{equation}\label{importantstep}
G(\sigma)=\frac1\Lambda\int_0^\sigma T_j(t)\,dt\leq\frac{C_T}{\Lambda}\,T_j(\sigma)\int_0^\sigma\Big(\frac{\sigma}{t}\Big)^{\gamma}dt
=\frac{C_T}{(1-\gamma)\Lambda}\,\sigma\,T_j(\sigma),
\end{equation}
and consequently
\begin{equation}\label{step1}
\sum_{i\geq0}w_i\,\Delta_i^{2}\;\leq\;\frac{2C_T}{1-\gamma}\;e .
\end{equation}

\medskip\noindent\textit{Step 2 (modular from above).} For every $\lambda>0$, since $\Phi$ is nondecreasing and
$v^{\ast}\leq\theta_{i+1}$ on $[\sigma_{i+1},\sigma_i]$,
\begin{equation}\label{modular upper}
\int_{\Omega}\Phi\Big(\frac v\lambda\Big)dx=\int_0^{\sigma_\star}\Phi\Big(\frac{v^{\ast}}{\lambda}\Big)d\varsigma
+\int_{\sigma_\star}^{|\Omega|}\Phi\Big(\frac{v^{\ast}}{\lambda}\Big)d\varsigma
\leq\frac12\sum_{i\geq0}\sigma_i\,\Phi\Big(\frac{\theta_{i+1}}{\lambda}\Big)+I_2,
\end{equation}
where $I_2$ denotes the second integral ($I_2=0$ if $\sigma_\star=|\Omega|$). If
\begin{equation}\label{S condition}
S:=\sum_{i\geq0}w_i\theta_{i+1}^{2}\leq\lambda^{2},
\end{equation}
then $(\theta_{i+1}/\lambda)^{2}G(\sigma_i)\leq S/\lambda^{2}\leq1$ for every $i$, and Lemma \ref{Phi vs G} gives
$\sigma_i\Phi(\theta_{i+1}/\lambda)\leq w_i\theta_{i+1}^{2}/\lambda^{2}$, so that
\begin{equation}\label{I1 bound}
\frac12\sum_{i\geq0}\sigma_i\,\Phi\Big(\frac{\theta_{i+1}}{\lambda}\Big)\leq\frac{S}{2\lambda^{2}}\leq\frac12 .
\end{equation}

\medskip\noindent\textit{Step 3 (case 1).} Here $\theta_0=0$ and $I_2=0$. Lemma \ref{hardy} and \eqref{step1} give
$$
S=\sum_{i\geq0}w_i\Big(\sum_{l\leq i}\Delta_l\Big)^{2}\leq C_H\sum_{i\geq0}w_i\Delta_i^{2}\leq\frac{2C_TC_H}{1-\gamma}\,e .
$$
With $\lambda^{2}:=\frac{2C_TC_H}{1-\gamma}e$, \eqref{S condition} holds, and \eqref{modular upper}, \eqref{I1 bound} give
$\int_\Omega\Phi(v/\lambda)\,dx\leq\frac12\leq1$. Hence $\|v\|_{L^\Phi(\Omega)}^{2}\leq\lambda^{2}$, which is assertion 1.

\medskip\noindent\textit{Step 4 (case 2: the level $\theta_0$).} By Chebyshev's inequality and \eqref{poincare basis},
\begin{equation}\label{theta0 bound}
\theta_0^{2}\leq\frac{1}{\sigma_\star}\int_0^{\sigma_\star}(v^{\ast})^{2}\,d\varsigma\leq\frac{\|v\|_{L^2(\Omega)}^{2}}{\sigma_\star}
\leq\frac{e}{\lambda_1\sigma_\star}.
\end{equation}
By \eqref{w decay}, $\sum_{i\geq0}w_i\leq\frac{C_T\,w_0}{1-2^{-q}}$ with $w_0=G(\sigma_\star)=\sigma_\star F(\sigma_\star)$.
Using $(a+b)^{2}\leq2a^{2}+2b^{2}$, Lemma \ref{hardy}, \eqref{step1} and \eqref{theta0 bound},
$$
S\leq2\theta_0^{2}\sum_{i\geq0}w_i+2C_H\sum_{i\geq0}w_i\Delta_i^{2}
\leq\Big(\frac{2C_T\,F(\sigma_\star)}{(1-2^{-q})\lambda_1}+\frac{4C_TC_H}{1-\gamma}\Big)e=\Gamma_\Omega\,e .
$$
Set $\lambda^{2}:=\Gamma_\Omega e$. Then \eqref{S condition} holds and \eqref{I1 bound} bounds the first part of
\eqref{modular upper} by $\frac12$.

For $I_2$ we may assume $\sigma_\star=r_0<|\Omega|$. We first check $\theta_0\leq\lambda t_0$. Since
$t_0^{2}=G(r_0)^{-1}=(r_0F(r_0))^{-1}$ and $\Gamma_\Omega\geq\frac{2C_TF(r_0)}{(1-2^{-q})\lambda_1}$,
$$
\lambda^{2}t_0^{2}=\frac{\Gamma_\Omega e}{r_0F(r_0)}\geq\frac{2C_T}{1-2^{-q}}\cdot\frac{e}{\lambda_1r_0}\geq\frac{e}{\lambda_1r_0}\geq\theta_0^{2}
$$
by \eqref{theta0 bound}. Hence $v^{\ast}(\varsigma)/\lambda\leq\theta_0/\lambda\leq t_0$ for $\varsigma\geq\sigma_\star$, so
$\Phi(v^{\ast}/\lambda)=F(r_0)(v^{\ast})^{2}/\lambda^{2}$ there by \eqref{defi Phi}, and
$$
I_2\leq\frac{F(r_0)}{\lambda^{2}}\|v\|_{L^2(\Omega)}^{2}\leq\frac{F(r_0)\,e}{\Gamma_\Omega e\,\lambda_1}
\leq\frac{1-2^{-q}}{2C_T}\leq\frac12 .
$$
Altogether $\int_\Omega\Phi(v/\lambda)\,dx\leq1$, i.e.\ $\|v\|_{L^\Phi(\Omega)}^{2}\leq\Gamma_\Omega\,e$.
\end{proof}

\begin{remark}\label{remark bounded support}
We close this section with some direct comments concerning the optimality in Theorem \ref{orlicz embedding}.
\begin{enumerate}
\item We emphasize that the proof of 1. does not use openness of $\Omega$. In particular, it holds for any $v\in D(\R^N)$, if $|\{v\neq 0\}|\leq r_0$ and $\Omega$ replaced by $\{v\neq 0\}$. We will use this fact later on.
\item Assumption \eqref{T doubleing} is a condition at $0$ only: if it holds with $(r_0,C_T,\gamma)$ and $r_1\in[r_0,J)$, then it holds
with $(r_1,\,C_T\,T_j(r_0)/T_j(r_1),\,\gamma)$. Hence, Theorem \ref{orlicz embedding}.1 holds for every open $\Omega$ with
$|\Omega|<J$, with a constant deteriorating as $|\Omega|\to J$. Changing $r_0$ changes $\Phi$ only on a bounded
interval and only by bounded factors, so the space $L^\Phi(\Omega)$ is unchanged.
\item\label{J is infinity} In view of the explicitness of $C$ in Theorem \ref{orlicz embedding}, it follows that if $J=\infty$ then the conclusion in Theorem \ref{orlicz embedding} can be extended to $\Omega=\R^N$ if \eqref{T doubleing} holds for all $r_0>0$ with the same $C_T$ ---we state this explicitly in Corollary \ref{orlicz embedding special} below.
\item\label{J finite} Contrary to \ref{J is infinity}., if $J<\infty$, then, in general the embedding cannot be true for $\Omega= \R^N$, in particular, $C$ must depend on $\Omega$, if $\Omega$ is an arbitrary open, bounded set (with $|\Omega|\geq J$). To see this, consider $N=1$ and $j=1_{B_1(0)}|\cdot|^{-1}$, so that $J=2$. Then $v_r=1_{(-r,r)}\in D(B_r)$ for all $r>0$. In particular, for $r>2$ we have
\begin{align*}
\cE(v_r,v_r)&=\int_{B_r}\int_{B_1(x)\setminus B_r}\frac{1}{|x-y|}\, dydx\leq 4\int_0^r\int_{r-x}^{\min\{r-x,1\}}\frac{1}{t}\, dt=4\int_{r-1}^r\int_{r-x}^{1}\frac{1}{t}\, dt\, dx\\
&=-4\int_{r-1}^r\ln(r-x)\, dx=-4\int_0^1\ln(t)\,dt=4.
\end{align*}
Since also
\begin{align*}
\cE(v_r,v_r)&=\int_{B_r}\int_{B_1(x)\setminus B_r}\frac{1}{|x-y|}\, dydx\geq \int_0^r\int_{r-x}^{\min\{r-x,1\}}\frac{1}{t}\, dt=1
\end{align*}
we have $E(v_r,v_r)\asymp 1$ for $r\to\infty$. On the other hand, for any $\lambda>0$,
$$
\int_{-r}^r\Phi(v(x)/\lambda)\, dx=\Phi(1/\lambda)2r,
$$
so that in view of Lemma \ref{lem Phi} and Example \ref{examples2}.2 we can find some $\lambda_{\ast}\in(0,1)$ such that
$$
\Phi(1/\lambda)\asymp \lambda^{-2}\quad\text{ for $\lambda \geq \lambda_{\ast}\quad$ and }\quad \Phi(1/\lambda)\asymp -\lambda^{-2}\ln(\lambda)\quad\text{for $\lambda\in(0,\lambda_{\ast})$.}
$$
Hence, for $r\to\infty$, it is 
$$
\|v_r\|_{L^{\Phi}((-r,r))}=\inf\{\lambda>0\;:\; \Phi(1/\lambda)2r\leq 1\}\asymp \inf\{\lambda \geq \lambda_{\ast}\;:\; r\leq  \lambda^2\}\asymp \sqrt{r},
$$
and thus 
$$
\frac{\|v_r\|_{L^{\Phi}((-r,r))}^2}{\cE(v_r,v_r)}\asymp r\to \infty\quad\text{for $r\to \infty$.} 
$$
Indeed, the above estimate is also true for any $N\in \N$, giving $v_r=1_{B_{r}}\in D(B_r)$ for any $r$ with
$$
\cE(v_r,v_r)\asymp r^{N-1}\quad\text{and}\quad \|v_r\|_{L^{\Phi}(B_r)}^2\asymp r^N.
$$
\end{enumerate}
\end{remark}

\begin{cor}\label{orlicz embedding special}
Assume \eqref{kernel compare}, \eqref{kernel levy}, $J=\infty$, and $T_j$ satisfies \eqref{T doubleing} for every $r_0>0$
with the same $C_T\geq1$, $\gamma\in(0,1)$. Then $G(r)\to\infty$ as $r\to\infty$,
$\Phi_\infty(t):=1/G^{-1}(t^{-2})$ is well defined for $t>0$, and
$$
\cE(v,v)\geq\frac{1-\gamma}{2C_TC_H}\,\|v\|_{L^{\Phi_\infty}(\R^N)}^{2}\qquad\text{for all }v\in D(\R^N).
$$
\end{cor}

\begin{proof}
By Lemma \ref{lem Phi}.1 with $r=1\leq t$, $G(t)\geq C_T^{-1}t^{q}G(1)\to\infty$. Let $\Phi_{r_0}$ denote the function
in \eqref{defi Phi}. For $t>t_0(r_0)$ we have $\Phi_\infty(t)=\Phi_{r_0}(t)$; for $t\leq t_0(r_0)$ we have
$G^{-1}(t^{-2})\geq r_0$ and thus $\Phi_\infty(t)=t^{2}F(G^{-1}(t^{-2}))\leq t^{2}F(r_0)=\Phi_{r_0}(t)$. Hence
$\|\cdot\|_{L^{\Phi_\infty}}\leq\|\cdot\|_{L^{\Phi_{r_0}}}$, and Theorem \ref{orlicz embedding}.1 gives the claim for
every $v\in D(\R^N)$ vanishing outside an open set of finite measure. For general $v$, take
$v_n\in C_c^\infty(\R^N)$ with $v_n\to v$ in $D(\R^N)$ and a.e.; since $\Phi_\infty$ is continuous, Fatou's lemma
gives $\|v\|_{L^{\Phi_\infty}}\leq\liminf_n\|v_n\|_{L^{\Phi_\infty}}$, and $\cE(v_n,v_n)\to\cE(v,v)$.
\end{proof}

\begin{example}\label{examples3}
Following the Examples \ref{examples} and \ref{examples2}, we have the following conclusions from Theorem \ref{orlicz embedding} and Corollary \ref{orlicz embedding special} for an open set $\Omega\subset \R^N$:
\begin{enumerate}
\item If $j(z)=|z|^{-N-2s}$, with $s\in(0,1)$ and $2s<N$, then the well-known Sobolev inequality 
$$
\int_{\R^N}\int_{\R^N}\frac{(u(x)-u(y))^2}{|x-y|^{N+2s}}\, dxdy\geq C\|u\|_{L^{\frac{2N}{N-2s}}(\Omega)}^2
$$
holds for any $u\in C^{\infty}_c(\Omega)$. Here, $C$ is independent of $\Omega$ and, since $J=\infty$, this implies that the inequality also holds for $\Omega=\R^N$ by approximation. 
\item If $j(z)=C_N1_{B_1(0)}(z)|z|^{-N}$ and $\Omega$ is bounded, then, for any $u\in C^{\infty}_c(\Omega)$,
$$
C_N\int_{\R^N}\int_{B_1(x)}\frac{(u(x)-u(y))^2}{|x-y|^{N}}\, dxdy\geq C\|u\|_{L^{\Phi}(\Omega)}^2,
$$
where $\Phi(t)\asymp t^2$ for small $t$ and $\Phi(t)\asymp t^2\ln(t)$ for large $t$. 
In addition, if $|\Omega|<|B_1(0)|/2$, then $C$ can be chosen to be independent of $\Omega$. We emphasize that in view of Example \ref{examples2}, it also holds $\Phi(t)\asymp t^2\ln(e+t)$ (with constants depending on $N$), so that Theorem \ref{orlicz embedding} recovers the result in \cite[Theorem 3.6]{AGV25}.
\item If $j(z) = C_{N,s} |z|^{-N-2s} \ln(|z|^{-1}) 1_{B_1(0)}$, with $s\in(0,1)$, $2s<N$, and $\Omega$ is bounded, then, for any $u\in C^{\infty}_c(\Omega)$,
$$
C_{N,s} \int_{\R^N}\int_{B_1(x)}\frac{(u(x)-u(y))^2}{|x-y|^{N+2s}} \ln(|x-y|^{-1})\, dxdy\geq C\|u\|_{L^{\Phi}(\Omega)}^2,
$$
where $\Phi(t)\asymp t^2$ for small $t$ and $\Phi(t) \asymp t^\frac{2N}{N-2s} (\ln(t))^\frac{N}{N-2s}$ for large $t$. 
In addition, if $|\Omega|<|B_1(0)|/2$, then $C$ can be chosen to be independent of $\Omega$. This gives an Orlicz embedding for the energy space
associated with the fractional logarithmic Laplacian.
For the fractional logarithmic Laplacian, the embedding
of the associated energy space was an open problem;
see \cite[Remark~1.3]{CCH26}.
The above inequality applies to this case
and identifies the Orlicz target space. The optimality of continuous embedding in this case is shown below in Theorem \ref{thm:opti-cts}.
\end{enumerate}
\end{example}

\begin{cor}[Compact embedding]\label{compact}
Assume $k$ and $j$ satisfy \eqref{kernel compare}, \eqref{kernel levy}, and let $T_j$ satisfies \eqref{T doubleing} with some $\gamma\in(0,1)$, $C_T\geq 1$, and $r_0\in(0,J)$. Let $\Omega\subseteq \R^N$ be an open bounded set, $\Phi$ be given through \eqref{defi Phi} and let $\Psi:[0,\infty) \to [0,\infty)$ be a Young function such that
\begin{equation}\label{compact:cond}
     \lim_{t \to \infty} \frac{\Psi(t)}{\Phi(t)} = 0.
\end{equation}
Then, the embedding $D(\Omega) \hookrightarrow L^\Psi(\Omega)$ is compact.
\end{cor}

\begin{proof}
By Theorem \ref{orlicz embedding} and
\cite[Theorem 3.2.6]{HH19}, the embedding
$D(\Omega)\hookrightarrow L^\Psi(\Omega)$ is continuous.
Let $(f_n)_{n \in \mathbb{N}}$ be bounded sequence in $D(\Omega)$. By the reflexivity of $D(\Omega)$ and 
\cite[Theorem 1.1]{JW20}, passing to a subsequence, we have
\[
f_n\rightharpoonup f \quad \text{in } D(\Omega),
\qquad
f_n\to f \quad \text{in } L^2(\Omega).
\]
In particular, $f_n\to f$ in $L^1(\Omega)$. By \eqref{compact:cond} and the monotonicity of $\Psi$, for
every $\eta>0$ there exists $C_\eta>0$ such that
\[
\Psi(t)\le C_\eta t+\eta\Phi(t)
\qquad \text{for all }t\ge0.
\]
Moreover, Theorem \ref{orlicz embedding} and \cite[Corollary 3.2.12]{HH19} gives
\[
M:=\sup_n\int_\Omega\Phi(|f_n-f|)\,dx<\infty.
\]
Consequently,
\[
\limsup_{n\to\infty}\int_\Omega\Psi(|f_n-f|)\,dx
\le \limsup_{n\to\infty} \left(C_\eta\|f_n- f\|_{L^1(\Omega)}+\eta M\right) =\eta M.
\]
Letting $\eta\downarrow0$ and applying
\cite[Lemma 3.3.3]{HH19} yields
$f_n\to f$ in $L^\Psi(\Omega)$, proving compactness.
\end{proof}

\begin{remark}
For the kernel
$j(z)=C_{N,s}|z|^{-N-2s}\log(|z|^{-1})\mathbf{1}_{B_1(0)}(z)$,
with $N>2s$ and $\Omega$ bounded, the above compact embedding
improves the known embeddings \cite[Proposition 1.5]{CCH26} for the fractional logarithmic
Laplacian. Its optimality is established in Theorem~\ref{sharp-compact} below. 
\end{remark}

\subsection{Sharpness of embeddings}\label{subsec-opti}

\begin{thm}\label{sharp-compact}
   Assume $k$ and $j$ satisfy \eqref{kernel compare}, \eqref{kernel levy}. Assume that $T_j$ satisfies \eqref{T doubleing} and let $\Phi$ be given through Lemma \ref{defi Phi}. Let $
\Omega$ be an open bounded set and assume that \eqref{scale mass compare} holds. Then the embedding $D(\Omega) \hookrightarrow L^\Phi(\Omega)$ is not compact. 
\end{thm}
\begin{proof}
    Without loss of generality, we can suppose $0 \in \Omega$. Consider a radial function 
    \begin{equation}\label{eta-reg}
        \eta \in C_c^\infty(B_1(0)), \quad 0 \leq \eta \leq 1, \ \text{and} \ \eta \equiv 1 \ \text{on} \  B_{\frac{1}{2}}(0).
    \end{equation}
Next, we define the family of functions 
\begin{equation}\label{familyoffunctions}
    u_r(x) = \frac{1}{\sqrt{r^N Q_j(r)}} \eta \left(\frac{x}{r}\right), \quad 0<r< \dist(0, \partial \Omega).
\end{equation}
\textit{Claim 1:} $u_r$ is bounded in $D(\Omega)$ and $\|u_r\|_{L^2(\mathbb{R}^N)} \to 0$ as $r \to 0.$
\\
Using \eqref{kernel compare} and the evenness of $j$, we obtain
\[
\mathcal E(u_r,u_r)
\leq\frac{\Lambda}{2}
\int_{\mathbb R^N}j(z)
\int_{\mathbb R^N}
|u_r(x+z)-u_r(x)|^2\,dx\,dz.
\]
The change of variables $y=x/r$ gives
\[
\int_{\mathbb R^N}|u_r(x+z)-u_r(x)|^2\,dx
=\frac{1}{Q_j(r)}
\int_{\mathbb R^N}
|\eta(y+z/r)-\eta(y)|^2\,dy.
\]
For every $h\in\mathbb R^N$, the translation estimate and the triangle inequality gives
\[
\|\eta(\cdot+h)-\eta\|_{L^2(\mathbb R^N)}^2
\leq C_\eta\min\{1,|h|^2\}.
\]
where \[
C_\eta
:=\max\left\{
\|\nabla\eta\|_{L^2(\mathbb R^N)}^2,\,
4\|\eta\|_{L^2(\mathbb R^N)}^2
\right\}.
\]
Consequently,
\begin{align*}
\mathcal E(u_r,u_r) \leq \frac{\Lambda C_\eta}{2Q_j(r)} \int_{\mathbb R^N} \min\left\{1,\frac{|z|^2}{r^2}\right\}j(z)\,dz =\frac{\Lambda C_\eta}{2} \frac{Q_j(r)}{Q_j(r)} = \frac{\Lambda C_\eta}{2} < \infty.
\end{align*}
Moreover, 
\[
\|u_r\|_{L^2(\Omega)}^2
=\frac{\|\eta\|_{L^2(\mathbb R^N)}^2}{Q_j(r)} 
\longrightarrow 0
\qquad\text{as }r\to0^+
\]
as claimed in Claim 1.\\
\textit{Claim 2}: There exists a constant $C>0$ (independent of $r$) such that $\|u_r\|_{\Phi} \geq C$.\\
Let $F_{\ast}$ as in \eqref{defi F ast} and note that by Definition of $\Phi$ we then have $\Phi(t)=t^2F_{\ast}(t)$ for $t\geq 0$ and $F_{\ast}$, c.f. Lemma \ref{lem:concentration-liminf} and Remark \ref{F ast and Phi}. Next, note that there exists $\ell \in (0,1)$ such that $|\Omega_\ell| >0$ where $\Omega_\ell:= \{x \in \R^N : \eta(x) > \ell\}$. By change of variables and using Lemma \ref{lem:concentration-liminf} for $r \in (0, r_1)$, we obtain 
\begin{equation}\label{lower:Orlicz-est}
\begin{split}
    \int_{\Omega} \Phi(u_r) ~dx  &= \frac{1}{r^N Q_j(r)} \int_{\Omega} \eta^2\left(\frac{x}{r}\right) F_\ast \left(\frac{1}{\sqrt{r^N Q_j(r)}} \eta \left(\frac{x}{r}\right)\right) ~dx\\
    & =\frac{1}{Q_j(r)} \int_{\Omega} \eta^2(y) F_\ast\left(\frac{1}{\sqrt{r^N Q_j(r)}} \eta (y)\right) ~dy \\
    & = \frac{\ell^2 |\Omega_\ell|}{Q_j(r)} F_\ast\left(\frac{1}{\sqrt{r^N Q_j(r)}} \ell\right) \geq \ell^2 |\Omega_\ell| c_{j,\ell} >0.
\end{split}
\end{equation}
This gives claim 2.\\
Now, we proceed by contradiction. Suppose that the embedding $D(\Omega) \hookrightarrow L^\Phi(\Omega)$ is compact. By \textit{Claims 1} and \textit{2}, and \eqref{lower:Orlicz-est}, there exists a $\tilde{u} \in \mathbb{H}(\Omega) \setminus \{0\}$ such that $u_k \rightharpoonup \tilde{u}$ in $D(\Omega)$, $u_k \to \tilde{u}$ in $L^\Phi(\Omega) \cap L^2(\Omega)$ and $u_k \to \tilde{u} \neq 0$ a.e. in $\Omega.$ But this contradicts the fact that $u_k \to 0$ a.e. in $\Omega$ and $\tilde{u} = 0$ a.e. in $\Omega.$
Hence, the theorem is proved.
\end{proof}

Next we are going to show that the space $D(\Omega)$ is not continuously embedded in a smaller space $L^\gamma(\Omega)$ than $L^\Phi(\Omega)$. In particular, we show that the inclusion map
\[
\mathcal{I}: D(\Omega) \to L^\gamma(\Omega) \quad \text{defined as} \quad \mathcal{I}(u)=u
\]
does not map bounded sets to bounded sets. Let $\gamma \colon [0,\infty) \to [0,\infty)$ be a Young function such that there exists a $\ell >0$
\begin{equation}\label{embd:cond:smaller}
        \lim_{\beta \to \infty} \frac{\gamma(\ell \beta)}{\Phi(\ell \beta)} =\infty.
    \end{equation} Then, $L^\gamma(\Omega)$ is a Banach space associated with $\gamma.$
   It is straightforward to see  via \cite[Theorem 3.2.6]{HH19} that $L^\gamma(\Omega) \hookrightarrow L^\Phi(\Omega).$

\begin{thm}\label{thm:opti-cts}
Assume $k$ and $j$ satisfy \eqref{kernel compare}, \eqref{kernel levy} and that $T_j$ satisfies \eqref{T doubleing}. Let $\Phi$ be given as in \eqref{defi Phi}. Let $
\Omega$ be an open bounded set and assume \eqref{scale mass compare} holds. Then $D(\Omega)$ is not continuously embedded in  $L^\gamma(\Omega).$
\end{thm}
\begin{proof}
Without loss of generality, we can assume that $\Omega$ contains 0. Let $\eta \in D(\Omega)$ defined in \eqref{eta-reg} such that $|\Omega_\ell| >0$. Denote
\[
A_u= \{u_r : 0<r< \dist(0, \partial \Omega)\},
\]
where $\{u_r\}$ is defined in \eqref{familyoffunctions}. By \textit{Claim 1} in Theorem \ref{sharp-compact}, the set $A_u$ is bounded in $D(\Omega).$ Next, we show that the set $A_u$ is not bounded in $L^\gamma(\Omega).$
On the contrary, we assume that there exists a constant $C>0$ such that
   \begin{equation}
   \label{bdd_gamma}
   \int_{\Omega} \gamma (|u_r|) ~dx \leq C \quad \text{for all} \  u_r \in A_u.
   \end{equation}  
   Applying change of variables, we deduce
\[
   \int_{\Omega} \gamma(|u_r|)~dx  = r^N \int_{\Omega} \gamma\left(\frac{\eta(x)}{\sqrt{r^N Q_j(r)}}\right)~dx \geq r^N |\Omega_\ell| \gamma\left(\frac{\ell}{\sqrt{r^N Q_j(r)}}\right).
\]
The property \eqref{embd:cond:smaller} implies that for every $M>0$, there exists a $\beta_0 \gg 1$ depending upon $M$ and $\ell$ such that
\begin{equation}\label{lower:est:gamma1}
    \gamma(\ell \beta)> M \Phi(\ell \beta) \quad \text{for all} \ |\beta|>\beta_0.
\end{equation} 
Now, by using \eqref{eq:concentration-liminf}, the notation of $F_{\ast}$ as in \eqref{defi F ast}, c.f. Remark \ref{F ast and Phi}, and the fact that $r^N Q_j(r) \to 0$ as $r \to 0$, for sufficiently small $r$, we obtain
\begin{equation}\label{lower:est:gamma2}
    \begin{split}
\int_{\Omega} \gamma(|u_r|)~dx > \frac{M \ell^2 |\Omega_\ell|}{Q_j(r)} F_\ast\left(\frac{\ell}{\sqrt{r^N Q_j(r)}}\right) \geq M \ell^2 |\Omega_\ell| c_{j,\ell}.
   \end{split}
\end{equation}
Finally, by choosing $r$ small enough and $M = \frac{2C}{\ell^2 |\Omega_\ell| c_{j,\ell}}$ in \eqref{lower:est:gamma1} and \eqref{lower:est:gamma2}, we get
\[\int_{\Omega} \gamma(|u_k|)~dx > M \ell^2 |\Omega_\ell| c_{j,\ell} = 2C\]
which is a contradiction. Hence, $A_u$ is not bounded in $L^\gamma(\Omega)$ and $D(\Omega)$ is not continuously embedded in $L^\gamma(\Omega).$
\end{proof}

\section{Proof of the boundedness}\label{sec:bounded}

In the following, given $\Omega\subset \R^N$ an open, bounded subset and $f:\Omega\times\R\to\R$, we consider solutions $u\in V(\Omega)$ to the problem
$$
\op u=f(x,u)\quad\text{in $\Omega$}
$$
in the sense that
$$
\cE(u,v)=\int_{\Omega} f(x,u)v\, dx\quad\text{for all $v\in D(\Omega)$,}
$$
where it is assumed that $u$ is such that the above integral is well defined for all $v\in D(\Omega)$. Here, $\cE$ is defined as in \eqref{defi bilinear} and $D(\Omega)$ and $V(\Omega)$ are the spaces as introduced in Section \ref{sec:prem}.

Throughout, we assume that $k:\R^N\times\R^N\to[0,\infty]$ and $j:\R^N\to[0,\infty]$ satisfy \eqref{kernel compare}, \eqref{kernel levy}, and that $T_j$, defined in \eqref{defi T}, satisfies \eqref{T doubleing} with some fixed $r_0\in(0,J)$, $C_T\geq1$, and $\gamma\in(0,1)$. With these, $G$, $F$, $\Phi$, $t_0$, and $F_\ast$ are given by \eqref{defi G}, \eqref{defi Phi}, and \eqref{defi F ast}, and $K_\Phi=4(4C_T)^{\frac{1}{1-\gamma}}$ denotes the doubling constant of Lemma \ref{lem Phi}.4.
Throughout, we put
$$
c_\Phi:=C_TK_\Phi^{\gamma}.
$$

\begin{thm}\label{thm bdd}
Let $k,j$ as above and let $\Omega\subset \R^N$ be open and bounded. Let $f:\Omega \times \R \to \R$ be a Carath\'eodory function such that there exist $K,\mu>0$ with
\begin{equation}\label{as f}
    |f(x,t)|\leq  K +\mu |t| F_{\ast}(|t|) \qquad \text{for all $t\in \R$ and almost every} \ x \in \Omega,
\end{equation}
where $F_{\ast}(t)=\Phi(t)/t^2$ is as defined in \eqref{defi F ast}. Moreover, assume one of the following:
\begin{enumerate}
\item $\mu<1$ and, for every $\gamma'\in(0,1)$, $T_j$ satisfies \eqref{T doubleing} with $\gamma'$ in place of $\gamma$, $C_T=1$, and some $r_0=r_0(\gamma')\in(0,J)$.
\item $\mu> 0$ and there are $r_1\in(0,J)$, $\beta>0$, and $C_L>0$ such that
\begin{equation}\label{as f case2}
T_j(r)\geq C_L\left(\frac{t}{r}\right)^{\beta} T_j(t)\quad\text{for all $0<r\leq t\leq r_1$.}
\end{equation}
\item It holds 
$$
\mu< \frac{1-\gamma}{2C_Tc_{\Phi}^2}\min\left\{\frac{1}{1+c_{\Phi}},\frac{1}{2c_{\Phi}}\right\}.
$$
\end{enumerate}
Let $h:\R^N\to\R$ be a measurable and let $u\in V(\Omega)$ with $u \in L^\infty(\R^N \setminus \Omega)$ satisfy
$$
h\ast u\in L^{\infty}(\Omega)\quad \text{and, weakly,}\quad \op u=f(x,u)+h\ast u \quad\text{in $\Omega$.}
$$
Then $u\in L^{\infty}(\R^N)$.
\end{thm}

The growth condition \eqref{as f} is formulated in terms of the critical Orlicz growth: by Theorem \ref{orlicz embedding}, $\Phi$ is the optimal target growth for $D(\Omega)$, and \eqref{as f} states that $|f(x,t)|$ grows at most like $\mu\,\Phi(t)/t$. The proof, however, compares $f$ with the energy level by level, and the energy only sees the kernel through $T_j$. We therefore introduce the \emph{level density} and its primitive
\begin{equation}\label{transition}
m(s):=\frac{1}{\Lambda}\,T_j\Big(\frac{1}{\Phi(s)}\Big)\quad\text{and}\quad M(s):=\int_0^s m(\tau)\, d\tau,\qquad s>0,
\end{equation}
and, for $t>0$, the shifted quantities
\begin{equation}\label{shifted M}
M_t(r):=M(t+r)-M(t)=\int_t^{t+r}m(\tau)\,d\tau\quad\text{and}\quad \widehat{M}_t(r):=\int_0^rM_t(\tau)\, d\tau,\qquad r\geq 0.
\end{equation}
Note that $1/\Phi(s)=G^{-1}(s^{-2})$ for $s>t_0$, so that $m(s)=\Lambda^{-1}T_j(G^{-1}(s^{-2}))$ for $s>t_0$.

\begin{lem}\label{helpful lemma 1}
In the situation above, the following hold.
\begin{enumerate}
\item The function $m$ is nondecreasing with $m(s)\to\infty$ for $s\to\infty$. Moreover, for $s\geq t_0$,
\begin{equation}\label{m vs Fast}
m(s)\leq F_\ast(s)\leq \frac{C_T}{1-\gamma}\,m(s)\qquad\text{and}\qquad m(2s)\leq c_\Phi\, m(s).
\end{equation}
\item For $s\geq 2t_0$, we have
\begin{equation}\label{M vs m}
\frac{s\,m(s)}{2c_\Phi}\leq M(s)\leq s\,m(s)\qquad\text{and hence}\qquad sF_\ast(s)\leq \frac{2c_\Phi C_T}{1-\gamma}\,M(s).
\end{equation}
\item Assume in addition the hypothesis of case 1 of Theorem \ref{thm bdd}. Then, for $s\to\infty$,
$$
\frac{m(2s)}{m(s)}\to 1,\qquad \frac{F_\ast(s)}{m(s)}\to 1,\qquad\text{and}\qquad \frac{M(s)}{s\,m(s)}\to 1.
$$
In particular, $sF_\ast(s)/M(s)\to1$ for $s\to\infty$.
\end{enumerate}
\end{lem}
\begin{proof}
For 1.: Since $\Phi$ is increasing and $T_j$ is nonincreasing, $m$ is nondecreasing. Since $1/\Phi(s)\to0$ for $s\to\infty$ by Lemma \ref{lem Phi}.3 and $T_j(r)\to\infty$ for $r\to0^+$ by Lemma \ref{basic properties of functions}, we have $m(s)\to\infty$. Let $s\geq t_0$ and put $\rho:=1/\Phi(s)$. Then $\rho\leq 1/\Phi(t_0)=r_0$ and $F_\ast(s)=F(\rho)$ by \eqref{defi Phi} and \eqref{defi F ast}. Since $T_j$ is nonincreasing,
$$
F(\rho)=\frac{1}{\Lambda\rho}\int_0^\rho T_j(\tau)\,d\tau\geq \frac{1}{\Lambda}T_j(\rho)=m(s),
$$
while \eqref{importantstep} implies $F(\rho)\leq \frac{C_T}{(1-\gamma)\Lambda}T_j(\rho)=\frac{C_T}{1-\gamma}m(s)$. For the doubling estimate, put $r:=1/\Phi(2s)$. Then $r\leq\rho\leq r_0$ and $\rho/r=\Phi(2s)/\Phi(s)\leq K_\Phi$ by Lemma \ref{lem Phi}.4, so that \eqref{T doubleing} gives
$$
m(2s)=\frac1\Lambda T_j(r)\leq \frac{C_T}{\Lambda}\Big(\frac{\rho}{r}\Big)^{\gamma}T_j(\rho)\leq c_\Phi\, m(s).
$$
For 2.: Since $m$ is nondecreasing, $M(s)\leq sm(s)$ and, using 1. with $s/2\geq t_0$,
$$
M(s)\geq\int_{s/2}^sm(\tau)\,d\tau\geq \frac s2\, m\Big(\frac s2\Big)\geq \frac{s\,m(s)}{2c_\Phi}.
$$
The last claim in \eqref{M vs m} follows by combining this with \eqref{m vs Fast}.\\
For 3.: Let $\gamma'\in(0,1)$ and let $r_0=r_0(\gamma')$ be as in case 1 of Theorem \ref{thm bdd}. Since \eqref{importantstep} only uses \eqref{T doubleing} on $(0,\sigma]$, it holds with $C_T=1$ and $\gamma'$ for $\sigma\leq r_0$. Hence, with $\rho=1/\Phi(s)$ as above and $s$ so large that $\rho\leq r_0$, we have $m(s)\leq F_\ast(s)\leq \frac{1}{1-\gamma'}m(s)$. Similarly, with $r=1/\Phi(2s)$ as above, $m(2s)\leq K_\Phi^{\gamma'}m(s)$ for $s$ large enough. Note that $K_{\Phi}=4^{(2-\gamma')/(1-\gamma')}$, since $C_T=1$, stays bounded for $\gamma'\to0$ and $\Phi$ remains unchanged on $(t_0,\infty)$, where $t_0=t_0(\gamma')=G(r_0)^{-\frac12}$. Letting $\gamma'\to0$, we find $F_\ast(s)/m(s)\to1$ and $m(2s)/m(s)\to 1$. By iteration and monotonicity of $m$, we also have $\lim\limits_{s\to\infty}\frac{m(s/\lambda)}{m(s)}= 1$ for every $\lambda>1$. And with the latter, for $\lambda>1$,
$$
1\geq \frac{M(s)}{s\,m(s)}\geq \frac{1}{s\,m(s)}\int_{s/\lambda}^s m(\tau)\,d\tau\geq \Big(1-\frac1\lambda\Big)\frac{m(s/\lambda)}{m(s)}\to 1-\frac1\lambda\quad\text{for $s\to\infty$,}
$$
and the claim follows by letting $\lambda\to\infty$.
\end{proof}

\begin{lem}\label{helpful lemma 2}
In the situation above, let $\delta\geq0$. Then the following hold.
\begin{enumerate}
\item For all $t\geq t_0$ and $r\geq 0$, we have
\begin{equation}\label{shift case 2}
r\,M_t(r)\leq 2(1+c_\Phi)\,\widehat M_t(r),
\end{equation}
and $m(s-\delta)\geq c_\Phi^{-1}m(s)$ for all $s\geq 2\max\{t_0,\delta\}$.
\item Assume in addition the hypothesis of case 1 of Theorem \ref{thm bdd}. Then, for every $\eta\in(0,1)$, there is $t_\eta\geq t_0$ such that
\begin{equation}\label{shift case 1}
r\,M_t(r)\leq \frac{2}{1-\eta}\,\widehat M_t(r)\quad\text{for all $t\geq t_\eta$ and $r\geq 0$,}
\end{equation}
and $m(s-\delta)\geq (1-\eta)\,m(s)$ for all $s\geq t_\eta$.
\end{enumerate}
\end{lem}
\begin{proof}
Let $t>0$. Since $m$ is monotone, $M_t$ is absolutely continuous with $M_t'(\tau)=m(t+\tau)$ for almost every $\tau>0$. Since $rM_t(r)-2\widehat M_t(r)$ vanishes for $r=0$ and has the derivative $rM_t'(r)-M_t(r)=rm(t+r)-M_t(r)$, we have
\begin{equation}\label{deficit}
\begin{split}
r\,M_t(r)-2&\widehat M_t(r)=\int_0^rD_t(\tau)\, d\tau,\\
 \text{ where }&D_t(\tau):=\tau m(t+\tau)-M_t(\tau)=\int_t^{t+\tau}\big(m(t+\tau)-m(\varsigma)\big)\, d\varsigma\geq0.
\end{split}
\end{equation}
For 1.: Let $t\geq t_0$. Clearly $D_t(\tau)\leq \tau m(t+\tau)$. Moreover, since $t+\tau/2\geq t_0$ and $t+\tau\leq 2(t+\tau/2)$ for $\tau>0$, Lemma \ref{helpful lemma 1}.1 gives
$$
M_t(\tau)\geq \int_{t+\tau/2}^{t+\tau}m(\varsigma)\,d\varsigma\geq \frac\tau2\, m\Big(t+\frac\tau2\Big)\geq \frac{\tau\, m(t+\tau)}{2c_\Phi}.
$$
Hence, $\int_0^rD_t(\tau)\,d\tau\leq 2c_\Phi\int_0^rM_t(\tau)\,d\tau=2c_\Phi \widehat M_t(r)$, and \eqref{shift case 2} follows from \eqref{deficit}. The latter statement follows immediately: If $s\geq 2\max\{t_0,\delta\}$, then $s-\delta\geq s/2\geq t_0$ and thus $m(s-\delta)\geq m(s/2)\geq c_\Phi^{-1}m(s)$, again, by Lemma \ref{helpful lemma 1}.1.\\
For 2.: Let $\eta\in(0,1)$. By Lemma \ref{helpful lemma 1}.3, there is $t_\eta\geq \max\{t_0,2\delta\}$ such that, for all $s\geq t_\eta$,
$$
m(2s)\leq (1+\eta)\, m(s),\qquad m(s/2)\geq (1-\eta)\,m(s),\qquad\text{and}\qquad s\,m(s)-M(s)\leq \frac\eta2\, s\,m(s).
$$
In particular, $m(s-\delta)\geq m(s/2)\geq(1-\eta)m(s)$ for $s\geq t_\eta$, which is the last assertion. It remains to show \eqref{shift case 1}. Let $t\geq t_\eta$. We claim that $D_t(\tau)\leq \eta\,\tau\, m(t+\tau)$ for all $\tau>0$. If $\tau\leq t$, then
$$
D_t(\tau)\leq \tau\big(m(2t)-m(t)\big)\leq \eta\,\tau\, m(t)\leq \eta\,\tau\, m(t+\tau).
$$
If $\tau>t$, put $a:=t+\tau$ and note that $a\geq t_\eta$ and $a<2\tau$. Then
$$
D_t(\tau)\leq \int_0^a\big(m(a)-m(\varsigma)\big)\,d\varsigma=a\,m(a)-M(a)\leq \frac\eta2\, a\, m(a)\leq \eta\,\tau\, m(t+\tau).
$$
Consequently, by \eqref{deficit},
$$
r\,M_t(r)-2\widehat M_t(r)\leq \eta\int_0^r\tau\, m(t+\tau)\,d\tau\leq \eta\, r\int_0^rm(t+\tau)\,d\tau=\eta\, r\, M_t(r),
$$
which is \eqref{shift case 1}, finishing the proof of this lemma.
\end{proof}

\begin{proof}[Proof of Theorem \ref{thm bdd}]
In view of Lemma \ref{helpful lemma 1} we fix the following quantities: In case 1, fix $\mu'\in(\mu,1)$ and use Lemma \ref{helpful lemma 1}.3 to fix $t_\ast\geq 2t_0$ such that $\mu sF_\ast(s)\leq \mu' M(s)$ for all $s\geq t_\ast$. In case 2 or 3, we put $t_\ast:=2t_0$ and $\mu':=\frac{2c_\Phi C_T}{1-\gamma}\mu$, so that, by Lemma \ref{helpful lemma 1}.2, also $\mu sF_\ast(s)\leq \mu' M(s)$ for all $s\geq t_\ast$. In this way, we have
\begin{equation}\label{bound on F ast}
\mu sF_\ast(s)\leq \mu' M(s)\quad\text{for $s\geq t_{\ast}$ with $\mu'>0$ and, in case 1, $\mu'<1$.}
\end{equation} 
Let
\[
\sigma:=\max\{t_{\ast},\|1_{\R^N\setminus \Omega}u\|_{L^{\infty}(\R^N)},\|h\ast u\|_{L^{\infty}(\Omega)}\}
\]
and, for $s\in\R$, $A_s:=\{u\geq s\}$. For $t\geq \sigma$, let $w_t:=(u-t)^+$, so that $w_t\in D(\Omega)$ by Lemma \ref{cut}. Note that $\{w_t>0\}=\{u>t\}\subset \Omega$ up to a null set.

\medskip\noindent\textit{Step 1 (truncation and level-wise formulation).} Let $t\geq\sigma$ and put $w:=w_t$. We show
\begin{equation}\label{levelwise}
I_t+\|w\|_{L^1(\Omega)}\int_\sigma^t \frac{1}{\Lambda}T_j(|A_s|)\, ds\leq (K+\sigma)\|w\|_{L^1(\Omega)}+\mu\int_\Omega uF_\ast(u)\,w\, dx,
\end{equation}
where
$$
I_t:=\frac{2}{\Lambda}\int_0^\infty|A_{t+\tau}|\int_0^\tau T_j(|A_{t+s}|)\,ds\,d\tau.
$$
First, as in Lemma \ref{cut}, using that $(u-t)^-w\equiv0$ and the symmetry of $k$,
\begin{align*}
\cE(u,w)&=\cE(u-t,w)=\cE(w,w)-\cE((u-t)^-,w)\\
&=\cE(w,w)+\int_{\R^N}w(x)\int_{\{u<t\}}(t-u(y))\,k(x,y)\,dy\,dx.
\end{align*}
For the first term, we use \eqref{eq rearranging} with $v=w$. Since, for $\tau,s>0$, we have $\{w\geq\tau\}=A_{t+\tau}$ and $\{w\leq s\}\supset\R^N\setminus A_{t+s}$, Lemma \ref{tail} gives
$$
\cE(w,w)\geq 2\int_0^{\infty}\!\!\int_0^{\tau}\int_{A_{t+\tau}}\int_{\R^N\setminus A_{t+s}}k(x,y)\,dy\,dx\,ds\,d\tau\geq I_t.
$$
For the second term, note that $t-u(y)\geq\int_\sigma^t1_{\{u(y)<s\}}\,ds$ if $u(y)<t$ and that 
$$
\{u<s\}=\R^N\setminus A_s\subset\{u<t\} \quad\text{for $s\leq t$.}
$$
Hence, by Fubini's theorem and Lemma \ref{tail},
\begin{align*}
\int_{\R^N}w(x)\int_{\{u<t\}}(t-u(y))\,k(x,y)\,dy\,dx&\geq \int_\sigma^t\int_{\R^N}w(x)\int_{\R^N\setminus A_s}k(x,y)\,dy\,dx\,ds\\
&\geq \|w\|_{L^1(\Omega)}\int_\sigma^t\frac1\Lambda T_j(|A_s|)\,ds.
\end{align*}
Finally, testing the equation with $w$ and using \eqref{as f} as well as $|h\ast u|\leq\sigma$ in $\Omega$ and $u>t\geq\sigma>0$ on $\{w>0\}$, we find
$$
\cE(u,w)=\int_\Omega\big(f(x,u)+h\ast u\big)w\,dx\leq (K+\sigma)\|w\|_{L^1(\Omega)}+\mu\int_\Omega uF_\ast(u)\,w\,dx.
$$
Combining these estimates gives \eqref{levelwise}.

\medskip\noindent\textit{Step 2 (from $F_\ast$ to $T_j$ using $m$ and $M$ in \eqref{transition}).} For the right-hand side of \eqref{levelwise}, the choice of $\mu'$ and $t_\ast\leq\sigma\leq t<u$ on $\{w>0\}$, see \eqref{bound on F ast}, give
\begin{equation}\label{rhs M}
\mu\int_\Omega uF_\ast(u)\,w\,dx\leq \mu'\int_\Omega M(u)\,w\,dx.
\end{equation}
For the left-hand side, we estimate the measures of the superlevel sets. By Theorem \ref{orlicz embedding}.2, $w_\sigma\in L^{\Phi}(\Omega)$, and since $\Phi$ is doubling by Lemma \ref{lem Phi}.4, also $\int_\Omega\Phi(w_\sigma)\,dx<\infty$. For $s>\sigma$, we have $w_\sigma\geq s-\sigma$ on $A_s$, so that
$$
|A_s|\,\Phi(s-\sigma)\leq\int_{A_s}\Phi(w_\sigma)\,dx\to 0\quad\text{for $s\to\infty$,}
$$
by dominated convergence, since $|A_s|\to0$. Hence
$$
\epsilon(s):=\sup_{s'\geq s}|A_{s'}|\,\Phi(s'-\sigma)+\frac1s
$$
is positive, nonincreasing, and satisfies $\epsilon(s)\to0$ for $s\to\infty$ and $|A_s|\leq\epsilon(s)/\Phi(s-\sigma)$ for $s>\sigma$. Fix $s_1>\sigma$ such that $\epsilon(s)\leq1$ for $s\geq s_1$ and, in case 2, additionally $1/\Phi(s_1-\sigma)\leq r_1$. Then, since $T_j$ is nonincreasing, for $s\geq s_1$,
\begin{equation}\label{level to m}
\frac1\Lambda T_j(|A_s|)\geq \frac1\Lambda T_j\Big(\frac{\epsilon(s)}{\Phi(s-\sigma)}\Big)\geq \kappa(s)\, m(s-\sigma),\quad \kappa(s):=\left\{\begin{aligned}&1&&\text{in case 1 and 3,}\\ &C_L\,\epsilon(s)^{-\beta}&&\text{in case 2,}\end{aligned}\right.
\end{equation}
where, in case 2, we used \eqref{as f case2} with $r=\epsilon(s)/\Phi(s-\sigma)\leq 1/\Phi(s-\sigma)\leq r_1$. Note that $\kappa$ is nondecreasing and, in case 2, $\kappa(s)\to\infty$ for $s\to\infty$.

\medskip\noindent\textit{Step 3 (controlling the shift from $u$ to $w=w_t$).} Let $\eta\in(0,1)$ to be fixed below depending on the cases 1, 2, and 3 and put
$$
\vartheta:=1-\eta\quad\text{and}\quad D:=\frac{1}{1-\eta}\quad\text{in case 1,}\quad \vartheta:=\frac{1}{c_\Phi}\quad\text{and}\quad D:=1+c_\Phi\quad\text{in case 2 and 3.}
$$
By Lemma \ref{helpful lemma 2} (with $\delta=\sigma$) and \eqref{level to m}, there is $s_2\geq s_1$ such that
\begin{equation}\label{level to m 2}
\begin{split}
\frac1\Lambda T_j(|A_s|)\geq &\vartheta\,\kappa(s)\, m(s)\quad\text{for $s\geq s_2$}\quad\text{and}\\
& r\,M_t(r)\leq 2D\,\widehat M_t(r)\quad\text{for $t\geq s_2$, $r\geq0$.}
\end{split}
\end{equation}
Let $t\geq 2s_2$ and, as before, $w=w_t$. We estimate the three terms in \eqref{levelwise}.

\textit{The energy term.} Since $\kappa$ is nondecreasing, \eqref{level to m 2} gives $\frac1\Lambda T_j(|A_{t+s}|)\geq\vartheta\kappa(t)m(t+s)$ for $s\geq0$, and hence, by \eqref{shifted M} and the layer cake representation,
\begin{equation}\label{energy term}
I_t\geq 2\vartheta\kappa(t)\int_0^\infty|A_{t+\tau}|\,M_t(\tau)\,d\tau=2\vartheta\kappa(t)\int_0^\infty|\{w\geq \tau\}|\,\widehat{M}_t'(\tau)\,d\tau=2\vartheta\kappa(t)\int_\Omega\widehat M_t(w)\,dx.
\end{equation}

\textit{The boundary term.} In case 1, \eqref{level to m 2} gives
$$
\int_\sigma^t\frac1\Lambda T_j(|A_s|)\,ds\geq (1-\eta)\int_{s_2}^tm(s)\,ds=(1-\eta)\big(M(t)-M(s_2)\big).
$$
In case 2, using \eqref{level to m 2} only on $[t/2,t]$ and Lemma \ref{helpful lemma 1}.1 and .2,
$$
\int_\sigma^t\frac1\Lambda T_j(|A_s|)\,ds\geq \vartheta\kappa(t/2)\int_{t/2}^tm(s)\,ds\geq \vartheta\kappa(t/2)\,\frac t2\, m\Big(\frac t2\Big)\geq \frac{\kappa(t/2)}{2c_\Phi^2}\, M(t).
$$
In both cases, we write this as $\int_\sigma^t\frac1\Lambda T_j(|A_s|)\,ds\geq b(t)M(t)-C_1$, where $C_1=(1-\eta)M(s_2)$ and $b(t)\equiv 1-\eta$ in case 1, $C_1=0$, $b(t)=\kappa(t/2)/(2c_\Phi^3)$ in case 2, and $C_1=0$, $b(t)\equiv 1/(2c_{\Phi}^3)$ in case 3.

\textit{The right-hand side.} On $\{w>0\}$, we have $M(u)=M(t)+M_t(w)$. Hence, by \eqref{rhs M} and \eqref{level to m 2},
\begin{align*}
\mu\int_\Omega uF_\ast(u)\,w\,dx&\leq \mu' M(t)\|w\|_{L^1(\Omega)}+\mu'\int_\Omega M_t(w)\,w\,dx\\
&\leq \mu' M(t)\|w\|_{L^1(\Omega)}+2D\mu'\int_\Omega\widehat M_t(w)\,dx.
\end{align*}
Note that all terms are finite, since $\int_\Omega\widehat M_t(w)\,dx\leq I_t/(2\vartheta\kappa(t))\leq \cE(w,w)/(2\vartheta\kappa(t))<\infty$ by \eqref{energy term}.

\medskip

Combining the estimates on the energy term \eqref{energy term} and the boundary term on the left with the right-hand side of \eqref{levelwise} estimate above into this inequality, we arrive at
\begin{equation}\label{final}
\begin{split}
2\big(\vartheta\kappa(t)-D\mu'\big)&\int_\Omega\widehat M_t(w_t)\,dx\\
&+\Big(\big(b(t)-\mu'\big)M(t)-C_1-K-\sigma\Big)\|w_t\|_{L^1(\Omega)}\leq 0, \text{ for $t\geq 2s_2$.}
\end{split}
\end{equation}
We consider next the coefficients $\vartheta\kappa(t)-D\mu'$ and $b(t)-\mu'$ in the three separate cases:\\
In case 1, we have $\vartheta\kappa-D\mu'=(1-\eta)-\frac{\mu'}{1-\eta}$ and $b-\mu'=1-\eta-\mu'$. Since $\mu'<1$, we may fix $\eta\in(0,1)$ with $\mu'<(1-\eta)^2$, so that both coefficients of the summands in \eqref{final} are positive.\\
In case 2, we may fix any $\eta$ and note that both $\vartheta\kappa(t)$ and $b(t)$ tend to $\infty$ for $t\to\infty$. Again, both coefficients are positive.\\
In case 3, noting that the assumption on $\mu$ gives
$$
\mu'=\frac{2c_{\Phi}C_T}{1-\gamma}\mu<\min\left\{\frac{1}{c_{\Phi}(1+c_{\Phi})},\frac{1}{2c_{\Phi}^3}\right\}
$$
it follows that $\vartheta \kappa-D\mu'=\frac{1}{c_{\Phi}}-(1+c_{\Phi})\mu'$ and $b(t)-\mu'=\frac{1}{2c_{\Phi}^3}-\mu'$ are positive as in the previous cases.\\
Since in all cases we have $M(t)\to\infty$ by Lemma \ref{helpful lemma 1} and $\int_\Omega\widehat M_t(w_t)\,dx\geq 0$, \eqref{final} implies $\|w_t\|_{L^1(\Omega)}=0$, i.e. $u\leq t$ almost everywhere.\\
Applying the same argument to $-u$, which solves the equation with $f$ replaced by $(x,t)\mapsto -f(x,-t)$, satisfying \eqref{as f}, and with $h\ast(-u)\in L^\infty(\Omega)$, finishes the proof.
\end{proof}

\begin{remark}\label{remark bdd}
\begin{enumerate}
\item The hypothesis in case 1 is equivalent to the slow variation of $T_j$ at $0$, i.e. $\frac{T_j(\lambda r)}{T_j(r)}\to1$ for $r\to0^+$ and every $\lambda>0$, and, by the monotonicity of $j^\ast$, to $\frac{rj^\ast(r)}{T_j(r)}\to0$ for $r\to0^+$.
\item The constants of the embedding in Theorem \ref{orlicz embedding} do not enter: the embedding is only used qualitatively in Step 2 to guarantee $|A_s|\Phi(s-\sigma)\to0$ for $s\to\infty$. However, through the definition of $\Phi$ in Theorem \ref{orlicz embedding} and since $\Phi(t)=t^2F_{\ast}(t)$, the optimality of the embedding into $L^{\Phi}(\Omega)$ is linked to the optimality of the boundedness of \textit{variational} solutions to $\op u=f(x,u)$ in $\Omega$. In the following examples below, we explain this optimality claim on an example.
\end{enumerate}
\end{remark}

\begin{remark}\label{final remarks}
Finally, let us comment on the assumption \eqref{T doubleing}.
\begin{enumerate}
\item Clearly, $\gamma=0$ is impossible, since $j\notin L^1(\R^N)$ due to the assumed singularity in zero. Moreover, $j\in L^1(\R^N)$ clearly has now gain in the embedding statements or the regularity in this generality.
\item By the Hardy-Littlewood inequality we have
$$
\infty>\int_{\R^N}\min\{1,|z|^2\}j(z)\, dz\geq \int_0^{\infty}\min\left\{1,\left(\frac{\rho}{|B_1|}\right)^{2/N}\right\}j^{\ast}(\rho)\, d\rho.
$$
Hence,
$$
\int_0^1\rho^{\frac{2}{N}-1}T_j(\rho)\, d\rho<\infty\quad\text{and}\quad \lim_{\rho\to0^+}\rho^{2/N}T_j(\rho)=0.
$$
From this, heuristically, the following might be concluded
\begin{itemize}
    \item In $N\geq 3$, if $T_j$ is regular enough, then \eqref{T doubleing} is satisfied;
    \item In $N=2$ operators  of order ``almost two'' are problematic in the sense that then $\gamma=1$;
    \item In $N=1$,  operators of order $1$ or larger are problematic in the sense that then even $\gamma>1$ is possible, c.f. the case $2s\geq N$.
\end{itemize}
We emphasize that in the last two cases $L^{\Phi}(\Omega)$ is not the right-target space in view of the classical Sobolev embedding for this relation.
\end{enumerate}
We close this remark with a short exposition of an example where $j$ is radially decreasing (through a mollification could even be smooth), satisfies \eqref{kernel levy}, but \eqref{T doubleing} fails for all $\gamma$, $r_0$, and $C_T$.\\
Consider the quantities, for $k\in \N$
$$
\rho_k=2^{-2k^2},\quad m_k=2^{k^2}, \quad r_k=|B_{\rho_k}|,\quad\text{and}\quad a_k=\frac{m_k}{r_k}.
$$
Let $j=\sum_{k\in\N} a_k 1_{B_{\rho_k}}$. Then a direct computation yields $j$ satisfies \eqref{kernel levy}, 
$$
T_j(r)=\sum_{k\in\N} a_k(r_k-r)^+
$$
and
$$
\op u(x)=\sum_{k\in\N} m_k\Big(u(x)-\frac{1}{r_k}\int_{B_{\rho_k}(x)}u(y)\, dy\Big)
$$
is a type of superposition operator of averaging operators. Putting $M_k:=\sum_{i=1}^{k}m_i\leq 2m_k$ it follows that
$$
T_j(r_{k+1})\leq M_k\quad \text{and}\quad T_j(\frac{r_{k+1}}{2})\geq \frac{m_{k+1}}{2}.
$$
Hence, for $k\in \N$, 
$$
\frac{ T_j(\frac{r_{k+1}}{2})}{ T_j(r_{k+1})}\geq \frac{m_{k+1}}{2M_k}\geq 2^{2k-1}\to\infty\quad\text{for $k\to\infty$.}
$$
Hence, \eqref{T doubleing} cannot hold for any $\gamma\geq0$, $C_T>0$, and $r_0<\infty$. We note that a boundedness statement and an Orlicz-type embedding could be recovered for this type of operators through the function $Q_j$. However, in that approach and extending this to the present other cases, the exact control of $f$ in Theorem \ref{thm bdd} would not be clear in view of an statement towards the optimality as discussed in this work.
\end{remark}

\begin{proof}[Proof of Corollary \ref{main thm log}]
Noting that $h\ast u\in L^{\infty}(\Omega)$ for $h=C_N|\cdot|^{-N}1_{\R^N\setminus B_1}$ and $u\in L^2(\Omega)$ the convolution part and linear part can be contained in an estimate $K'+ \mu' |t| |\ln|t||$ for $t$ large enough with possibly larger $K'>K$ and $\mu'\in(\mu,\frac{4}{N})$. From here, noting that $j=C_N|\cdot|^{-N}1_{B_1}$ satisfies the assumptions of Theorem \ref{thm intro bdd} in case 1, it follows that $u$ is bounded. Then, the results of \cite{JKW23,CLS24,HSLRS25} imply the continuity of $u$ in $\Omega$ and, if $\partial \Omega$ is regular enough, then also $u\in C(\overline{\Omega})$ with the stated boundary regularity.
\end{proof}

\section*{Use of AI tools}
The construction of $\Phi$ through the functions $G$ and $F$ in \eqref{defi G}, and the layer-cake argument in the proof of Theorem~\ref{thm bdd}, arose from discussions with the AI model Claude Opus 5.5 (Anthropic). AI tools were also used for language editing and the explicit counterexample to \eqref{T doubleing} at the end of Remark \ref{final remarks}. All arguments were checked and rewritten by the authors, who take full responsibility for the content of this paper.

\section*{Acknowledgment} The first author gratefully acknowledges the financial support of the Anusandhan National Research Foundation (ANRF), India, under Grant No. ANRF/ARGM/2025/ 000272/MTR.

\bibliographystyle{alpha}

\end{document}